\documentclass[11pt]{amsart}

\usepackage[T1]{fontenc}
\usepackage{lmodern}
\usepackage[english]{babel}
\usepackage{amssymb,mathtools,needspace}
\usepackage[hidelinks,unicode=true,bookmarksopen=true,
  bookmarksdepth=3,bookmarksopenlevel=1,bookmarksnumbered=true]{hyperref}
\usepackage{bookmark}
\usepackage{tikz}
\selectcolormodel{gray}
\usetikzlibrary{arrows.meta,calc,positioning}

\allowdisplaybreaks[1]

\newtheorem*{mainthm}{Main Theorem}
\newtheorem{keyprop}{Proposition}

\newtheorem{theorem}{Theorem}[section]
\newtheorem{lemma}[theorem]{Lemma}
\newtheorem{proposition}[theorem]{Proposition}
\theoremstyle{definition}
\newtheorem*{question}{Question}
\theoremstyle{remark}
\newtheorem*{remark}{Remark}
\numberwithin{equation}{section}

\newcommand{\C}{\mathbb{C}}
\newcommand{\R}{\mathbb{R}}
\newcommand{\D}{\mathbb{D}}
\newcommand{\PP}{\mathbb{P}}
\newcommand{\sph}{\widehat{\C}}
\newcommand{\cB}{\mathcal{B}}
\newcommand{\Bf}{\cB_{f}}
\newcommand{\Bg}{\cB_{g}}
\newcommand{\Om}{\Omega}
\newcommand{\sig}{\mathfrak{c}}
\newcommand{\prz}{\pi_{z}}
\newcommand{\prw}{\pi_{w}}
\DeclareMathOperator{\Rp}{Re}
\DeclareMathOperator{\Ip}{Im}
\DeclareMathOperator{\Int}{int}

\title[A Non-Locally Connected Fatou Boundary in $\C^{2}$]%
{A Bounded Fatou Component with\\
Non-Locally Connected Boundary for a\\
Regular Polynomial Endomorphism of~$\C^{2}$}
\author{Duomao Du}
\address{School of Mathematical Sciences,
Zhejiang University, Hangzhou, 310027, China}
\email{dudm@zju.edu.cn}
\date{December 16, 2026}
\keywords{Fatou component, parabolic implosion, polynomial skew product,
local connectivity}
\hypersetup{pdftitle={A Bounded Fatou Component with Non-Locally Connected Boundary
  for a Regular Polynomial Endomorphism of \unichar{8450}\unichar{178}},
  pdfauthor={Duomao Du},
  pdfsubject={Cubic skew products, parabolic implosion and local connectivity}}

\ExplSyntaxOn
\NewDocumentCommand{\DefineFigure}{m +m}
  { \tl_const:cn { c_nlc_figure_#1_tl } {#2} }
\NewDocumentCommand{\InsertFigure}{m}
  { \tl_use:c { c_nlc_figure_#1_tl } }
\NewDocumentCommand{\LoadFigureCode}{m}
  {
    \cs_set:Npn \nlc_skip_text:w ##1 \NLCFigureCode { }
    \exp_after:wN \nlc_skip_text:w \tex_input:D #1 \scan_stop:
  }
\ExplSyntaxOff
\IfFileExists{\jobname.tex}{\LoadFigureCode{\jobname.tex}}%
  {\IfFileExists{NLC-Fatou.tex}{\LoadFigureCode{NLC-Fatou.tex}}{\LoadFigureCode{main.tex}}}

\begin{document}
\begin{abstract}
We consider the regular polynomial endomorphism of $\C^{2}$ given by
\[
  (z,w)\longmapsto
  \left(z+z^{2}+z^{3}+\frac{\pi^{2}}{4}w,\ w-w^{2}+w^{3}\right).
\]
We prove that its holomorphic extension to $\PP^{2}$ has two completely invariant
Fatou components that are bounded in $\C^{2}$.
On both components, the iterates converge locally uniformly to $(0,0)$.
The two components have a common boundary, which is not locally connected at any
point of the parabolic basin of $0$ in the invariant line $w=0$.
The proof uses two parabolic passages near the origin.
By varying the waiting time between them, we control the phase of the second passage.
\end{abstract}
\maketitle

\tableofcontents

\section*{Introduction}
\renewcommand{\theequation}{\arabic{equation}}
In this paper we construct a regular polynomial endomorphism of $\C^{2}$ with two
bounded, completely invariant Fatou components whose common boundary is not locally connected.

\subsection*{Background and examples}
Two disjoint bounded domains in the plane can have the same boundary.
Let $\D^{\pm}$ be the upper and lower halves of the unit disk $\D$,
and consider the homeomorphism
\[
  h:\D\longrightarrow\D,\quad
  h(z)=z\exp\!\left(\frac{i}{1-|z|^{2}}\right).
\]
The domains $U^{\pm}=h(\D^{\pm})$ are simply connected.
Since $h$ maps each half of the real diameter to a spiral accumulating on the entire
unit circle (\mbox{Figure~\ref{fig:spirals}}), we have
\[
  \partial U^{+}=\partial U^{-}=h((-1,1))\cup\partial\D.
\]
This boundary is not locally connected at any point of $\partial\D$.

\InsertFigure{spirals}

In fact, the common boundary of two disjoint bounded plane domains cannot be locally connected.
Otherwise, by a lemma of Pilgrim and Tan \cite[Lemma~5.1]{PT}, it would be a Jordan curve,
and one of the two domains would be unbounded.

In one complex variable, a rational map of degree at least two has at most two
completely invariant Fatou components.
If there are two, their common boundary is a Jordan curve (see Fatou \cite[\S76]{Fatou}
and Steinmetz \cite[\S3]{Steinmetz}).
If the iterates on both components converge to the same parabolic fixed point,
this curve is even a quasicircle \cite[Theorem~4]{Steinmetz}.

For a polynomial, one of these two components must be the basin of infinity, which is completely invariant.
Roesch and Yin \cite[Theorem~A]{RY} proved that every bounded Fatou component of a
polynomial is a Jordan domain unless it eventually maps onto a Siegel disk.
In particular, every bounded immediate parabolic basin of a polynomial is a Jordan domain.

Every polynomial in one variable extends holomorphically to the Riemann sphere.
In higher dimensions this imposes a restriction.
A polynomial map $F:\C^{2}\to\C^{2}$ of degree $d\geqslant 2$ is called \emph{regular}
if it extends to a holomorphic endomorphism of $\PP^{2}$.
Equivalently, the homogeneous part $F_{d}$ of degree $d$ satisfies $F_{d}^{-1}(0)=\{0\}$
(see Bedford and Jonsson \cite{BJ}).

\Needspace{5\baselineskip}
Can a bounded Fatou component of a regular polynomial endomorphism of $\C^{2}$
have a non-locally connected boundary?
Can two distinct bounded, completely invariant Fatou components of such a map
have the same non-locally connected boundary?

For a regular polynomial map we consider its holomorphic extension to $\PP^{2}$.
Otherwise we work on $\C^{2}$.
In both cases the Fatou set is the largest open set on which the iterates form
a normal family of maps into $\PP^{2}$.
Its connected components are called Fatou components.
A Fatou component is \emph{bounded} if its closure in $\PP^{2}$ is disjoint from the line at infinity.
We write $\D(a,r)=\{z\in\C:|z-a|<r\}$.

\Needspace{6\baselineskip}
To see the role of boundedness, consider the product map
\[
  (z,w)\longmapsto(p(z),w^{2}),\quad p(z)=z^{2}-3.
\]
This map is regular.
Let $A$ be the immediate basin of the superattracting fixed point $\xi=[1:0:0]$.
Since the critical point of $p$ escapes to infinity, the filled Julia set $K(p)$ coincides
with $J(p)$ and is a Cantor set \cite{Mil}.
We claim that
\[
  \partial A\cap\bigl(\C\times\D(0,1)\bigr)
    =J(p)\times\D(0,1).
\]
Indeed, for $|w|<1$, the orbit of $(z,w)$ is bounded if $z\in K(p)$ and converges to $\xi$ otherwise.
The set $(\C\setminus K(p))\times\D(0,1)$ is connected and intersects every neighborhood of $\xi$.
It is therefore contained in $A$.
In particular, $A$ is unbounded in the affine chart.
Since every connected subset of $J(p)\times\D(0,1)$ projects onto a single point of $J(p)$,
the boundary of $A$ is nowhere locally connected in the cylinder $|w|<1$.

On the other hand, let $U$ and $V$ be bounded periodic Fatou components of two polynomials
and assume that neither is a Siegel disk.
By the theorem of Roesch and Yin, both $U$ and $V$ are Jordan domains.
Hence $\overline{U}\times\overline{V}$ is homeomorphic to a closed bidisk,
and $\partial(U\times V)$ is homeomorphic to the $3$-sphere.

We now turn to an example from Milnor's work on hyperbolic components \cite[pp.~19--30]{M14}.
In Milnor's setting, the map $\zeta\mapsto\zeta^{2}+z$ sends one copy of $\C$ to another.
Keeping $\lambda$ fixed, we iterate $p_{\lambda}(\zeta)=\zeta^{2}+\lambda\zeta$
on the second copy, starting at the critical value $z$ of the first map.
The \emph{universal capture component} is the domain
\[
  \mathcal{H}=\{(z,\lambda)\in\C^{2}:|\lambda|<1,\quad
  p_{\lambda}^{n}(z)\rightarrow 0\}.
\]
We observe that Milnor's parameter domain $\mathcal{H}$ is a bounded,
completely invariant Fatou component of the polynomial map
\[
  F(z,\lambda)=(p_{\lambda}(z),\lambda).
\]
Indeed, $\mathcal{H}$ is bounded since $|p_{\lambda}^{n}(z)|\rightarrow\infty$ for $|z|>2$ and $|\lambda|<1$.
Complete invariance follows from the definition of $\mathcal{H}$ and the surjectivity of $p_{\lambda}$.
For $|\lambda|\leqslant r<1$, the maps $p_{\lambda}$ are uniformly contracting on a common disk about $0$.
Thus $F^{n}(z,\lambda)\rightarrow(0,\lambda)$ locally uniformly on $\mathcal{H}$
and, by normality and the identity theorem, on the Fatou component $\mathcal{U}$ containing it.
If $\mathcal{U}$ met $\{|\lambda|\geqslant 1\}$, it would contain a disk
$D\times\{\lambda_{0}\}$ with $|\lambda_{0}|>1$.
Every point of $D$ would then converge under $p_{\lambda_{0}}$ to the repelling fixed point $0$
and hence eventually land on it.
This is impossible since the backward orbit of $0$ is countable.
Thus $\mathcal{U}\subset\C\times\D$, so $\mathcal{U}=\mathcal{H}$.

Milnor \cite[Theorem~2]{M14} proved that $\overline{\mathcal{H}}$ is not locally connected.
It follows that $\partial\mathcal{H}$ is not locally connected either.
Indeed, let $p\in\partial\mathcal{H}$.
We can enlarge a small connected neighborhood of $p$ in $\partial\mathcal{H}$ to
one in $\overline{\mathcal{H}}$ by joining each point of $\mathcal{H}$ sufficiently
close to $p$ to a nearest boundary point by a line segment.

However, $F$ is not regular.
More generally, let $q$ be a polynomial of degree $d\geqslant 2$ with leading homogeneous part $q_{d}$.
The homogeneous part of degree $d$ of the map $(z,w)\mapsto(q(z,w),w)$ is $(q_{d},0)$.
Since $q_{d}$ vanishes in some direction in $\PP^{1}$, this map is never regular.

Milnor \cite[pp.~28--30]{M14} uses a rectangle in the Lavaurs phase plane to construct
closed curves $C_{k}$ in the $\lambda$-plane tending to $1$.
For a suitable $z_{0}$, each $C_{k}$ surrounds a parameter $\lambda_{k}$
with $(z_{0},\lambda_{k})\in\overline{\mathcal{H}}$.
For some fixed disk $D$ about $z_{0}$, every $D\times C_{k}$ is disjoint from $\overline{\mathcal{H}}$.

In Milnor's example $\lambda$ varies along $C_{k}$ but stays fixed along each orbit.
In our example $w$ moves in a parabolic basin.
For each $z$ in a fixed disk, we construct closed curves of initial values $w$ along which $(z,w)$ escapes.
Each curve surrounds a value of $w$ for which $(z,w)$ lies on the common boundary.

\Needspace{9\baselineskip}
\subsection*{Our main result}
We consider the following polynomial skew product in the family studied by
Astorg, Buff, Dujardin, Peters and Raissy \cite{ABDPR}.
\[
  \begin{gathered}
    P(z,w)=(f_{w}(z),g(w)),\quad f_{w}(z)=f(z)+\pi^{2} w/4,\\
    f(z)=z+z^{2}+z^{3},\quad g(w)=w-w^{2}+w^{3}.
  \end{gathered}
\]

The leading homogeneous part of $P$ is $(z^{3},w^{3})$. Hence $P$ is regular.

The restriction of $P$ to the invariant line $w=0$ is identified with $f$.
We denote by $\Bf$ and $\Bg$ the parabolic basins of $0$ for $f$ and $g$, respectively.
More precisely, for $h=f,g$, we write
\[
  \cB_{h}=\{u\in\C:h^{j}(u)\rightarrow 0,\quad h^{j}(u)\ne0\text{ for all }j\geqslant 0\}.
\]

\pdfbookmark[3]{Main Theorem}{result.main}
\begin{mainthm}\phantomsection
The map $P$ has two distinct bounded, completely invariant Fatou components $\Om_{+}$
and $\Om_{-}$ on which the iterates of $P$ converge locally uniformly to $(0,0)$.
Their common boundary $X=\partial\Om_{+}=\partial\Om_{-}$ contains $\Bf\times\{0\}$
and is not locally connected at any point of this set.
\end{mainthm}

Recall that $X$ is \emph{locally connected at $p$} if $p$ has a basis of connected neighborhoods in $X$.

For $h=f$ or $g$, the basin $\cB_{h}$ is completely invariant by definition.
Let $B$ be the immediate parabolic basin of $0$ for $h$.
Since $h$ is real and $0$ is a simple parabolic fixed point, $B$ is invariant under complex conjugation.
It contains a critical point of $h$ \cite{Mil} and hence both finite critical points,
which are complex conjugates.
In particular, $J(h)$ is connected.
It follows from Roesch and Yin \cite[Theorems~A and~B]{RY} that $B$ is a Jordan domain
and $K(h)=\overline{B}$.
Thus $\cB_{h}=B=\Int K(h)$ and $J(h)=\partial\cB_{h}$.

The set $\Bf\times\{0\}$ is a Fatou component of the restriction of $P$ to the invariant line.
Every point of this component lies in $X$ and is accessible from both $\Om_{+}$ and $\Om_{-}$.
To study $X$ near $(z,0)$, we fix $z\in\Bf$ and vary $w$ near $0$.

Let $\prz$ and $\prw$ denote the coordinate projections and write $(z_{j},w_{j})=P^{j}(z,w)$.
The map $P$ sends the fiber $\C\times\{w_{j}\}$ to the fiber $\C\times\{w_{j+1}\}$,
where $w_{j+1}=g(w_{j})$, by the polynomial $z_{j}\mapsto f_{w_{j}}(z_{j})$.
Thus
\[
  P^{n}(z,w)=(Q_{w,n}(z),g^{n}(w)),\quad
  Q_{w,n}=f_{g^{n-1}(w)}\circ\cdots\circ f_{w}\quad(n\geqslant 1).
\]
We set $Q_{w,0}=\mathrm{id}$.
Then $Q_{0,n}=f^{n}$, and for every $w\in\C$ and all $n,k\geqslant 0$ we have
$Q_{w,n+k}=Q_{g^{n}(w),k}\circ Q_{w,n}$.
For $w\in\Bg$, the \emph{fiber Julia set} $J_{w}$ is the set of points $z\in\C$ at
which the family $\{Q_{w,n}\}_{n\geqslant 0}$ is not normal as a family of maps into $\PP^{1}$.

We first explain how the two Fatou components arise.
The rational map $T(z)=z/(1-z^{2})=z+z^{3}+O(z^{5})$ has two attracting directions at $0$,
namely $i$ and $-i$.
Its two completely invariant parabolic basins are the upper and lower half-planes,
as one sees in the coordinate $u=-1/z$, in which $T$ becomes $u\mapsto u-1/u$ \cite[\S6, Example~I]{McM}.

The map $f$ has only one attracting direction at $0$.
The two Fatou components arise in nearby fibers.
Indeed, for small $w>0$, the leading terms $z^{2}+\pi^{2} w/4$ of $f_{w}(z)-z$
vanish at $z=\pm(\pi i/2)\sqrt{w}$.
We construct two families of trapping disks near these two points (Figure~\ref{fig:qtrajectory}).

\pdfbookmark[3]{Proposition A}{result.components}
\begin{keyprop}[The Fatou components]\label{prop:components}
The map $P$ has two distinct Fatou components $\Om_{+}$ and $\Om_{-}$ contained in
the bidisk $\D(0,4)\times\D(0,4)$.
The two components are complex conjugates of each other.
Each component is completely invariant in the sense that
\[
  P^{-1}(\Om_{\pm})=\Om_{\pm}=P(\Om_{\pm}).
\]
On each component, $(z_{n},w_{n})\rightarrow(0,0)$ and $nw_{n}\rightarrow 1$ locally uniformly.
The components have a common boundary $X=\partial\Om_{+}=\partial\Om_{-}$ satisfying
\[
  K(f)\times\{0\}\subset X,\quad
  J_{w}\times\{w\}\subset X\quad(w\in\Bg).
\]
\end{keyprop}

In Section~\ref{sec:construction}, we use a moving M\"obius coordinate in which the possible
increases in modulus at successive iterates have summable upper bounds (Lemma~\ref{lem:mobius}).
We can therefore let the radii of the disks increase from one fiber to the next
while keeping them bounded away from $1$.
This gives two forward invariant domains.
We show that $\Ip z_{n}$ is eventually positive on compact subsets of $\Om_{+}$
and eventually negative on compact subsets of $\Om_{-}$.
In particular, $\Om_{+}\ne\Om_{-}$.

In Section~\ref{sec:invariance}, we use the same estimate in a different way.
We choose fibers in which the contraction of the leading term dominates the error.
This allows us to take the initial radius arbitrarily close to $1$ and obtain
a non-degenerate limiting disk in the $z$-plane.
We show that, for every compact set $K\subset\Bf$, there are $w_{+}$ and $w_{-}$
arbitrarily close to $0$ such that
\[
  K\times\{w_{\pm}\}\subset\Om_{\pm}.
\]
This is the key to complete invariance.
The same construction shows that every point of $\Bf\times\{0\}$ is accessible
from both components (Figure~\ref{fig:segment-boundary}).
Recall that in Figure~\ref{fig:spirals} no point of the unit circle is accessible
from either $U^{+}$ or $U^{-}$.

To prove that the two boundaries coincide, we first work over $\Bg$.
Any bidisk in $\C\times\Bg$ meeting either boundary contains a point with bounded orbit
and a point whose orbit escapes.
Using Harnack's inequality, we show that such a bidisk must meet both components.
Finally, we show that each boundary is the closure of its part over $\Bg$.

We now describe the separation needed to prove that $X$ is not locally connected.
For each $z$ in a fixed disk in $\Bf$, we construct a sequence of Jordan curves in
the $w$-plane tending to $0$.
For every $w$ on one of these curves, the orbit of $(z,w)$ escapes to infinity.
Each curve encloses a point $w$ such that $(z,w)\in X$.

We write $U\Subset V$ when $\overline{U}$ is a compact subset of $V$, and $\partial_{U}$
for the boundary relative to $U$.
For an open set $\mathcal{T}\subset Q\times\C$, its vertical section at $z\in Q$ is
$\mathcal{T}(z)=\{w:(z,w)\in\mathcal{T}\}$.

\pdfbookmark[3]{Proposition B}{result.separation}
\begin{keyprop}[Separation]\label{prop:separation}
Fix $z_{*}\in\Bf$.
There is a disk $Q=\D(z_{*},\rho)\Subset\Bf$ and, for every sufficiently large integer $n$,
an open set $\mathcal{T}_{n}\subset Q\times\Bg$ and a holomorphic map $\gamma_{n}:Q\rightarrow\Bg$ such that
\begin{equation}\label{eq:wall}
  \begin{gathered}
    X\cap\partial_{Q\times\C}\mathcal{T}_{n}=\varnothing,\\
    (z,\gamma_{n}(z))\in X\cap\mathcal{T}_{n}\quad\text{for every }z\in Q.
  \end{gathered}
\end{equation}
The sets $\mathcal{T}_{n}$ are pairwise disjoint and $\gamma_{n}\rightarrow 0$ uniformly on $Q$.
In fact, every point of $\partial_{Q\times\C}\mathcal{T}_{n}$ escapes to infinity under iteration of $P$.
\end{keyprop}

To see how the separation works, fix $z=z_{*}$ and put $X_{z_{*}}=\{w\in\C:(z_{*},w)\in X\}$.
In Section~\ref{sec:separate} we construct the sections $\mathcal{T}_{n}(z_{*})$ as
pairwise disjoint Jordan domains accumulating at $0$ (Figure~\ref{fig:w-slice}).

\InsertFigure{w-slice}

The curve $\partial\mathcal{T}_{n}(z_{*})$ separates $\gamma_{n}(z_{*})$ from $0$ and misses $X_{z_{*}}$.
Since $\gamma_{n}(z_{*})\rightarrow 0$, every neighborhood of $0$ in $X_{z_{*}}$ is disconnected.
A connected subset of $X$, however, may leave the slice $z=z_{*}$.
This is why we let $z$ vary in a disk $Q$ independent of $n$.
We call $\mathcal{T}_{n}$ a \emph{tube} and its relative boundary in $Q\times\C$
its \emph{wall} (Figure~\ref{fig:tubes}).

\InsertFigure{tubes}

\Needspace{10\baselineskip}
\pdfbookmark[2]{Proof of the Main Theorem}{proof.main}
\begin{proof}[Proof of the Main Theorem]
By Proposition~\ref{prop:components}, it remains to prove that $X$ is not locally connected
at $p_{*}=(z_{*},0)$ for each $z_{*}\in\Bf$.
Take $Q=\D(z_{*},\rho)$, $\mathcal{T}_{n}$ and $\gamma_{n}$ as in Proposition~\ref{prop:separation}.
Then
\[
  p_{n}=(z_{*},\gamma_{n}(z_{*}))\in X\cap\mathcal{T}_{n},\quad
  p_{n}\longrightarrow p_{*}.
\]
Since $0\notin\Bg$, we have $p_{*}\notin\mathcal{T}_{n}$ for every $n$.

By \eqref{eq:wall}, the wall of $\mathcal{T}_{n}$ misses $X$.
Hence $X\cap\mathcal{T}_{n}$ is both open and closed in $X\cap(Q\times\C)$.
Any connected set $E\subset X$ containing both $p_{*}$ and $p_{n}$ must therefore leave $Q\times\C$.
At a point $(z,w)$ of $E$ outside this cylinder we have $|z-z_{*}|\geqslant\rho$,
so $\operatorname{diam} E\geqslant\rho$.
Every neighborhood of $p_{*}$ in $X$ contains $p_{n}$ for all large $n$.
Thus every connected neighborhood of $p_{*}$ in $X$ has diameter at least $\rho$.
\end{proof}

In fact, since $P$ is open and $P^{-1}(X)=X$, it is easy to see that $X$ is not locally
connected at any point of the backward orbit of $\Bf\times\{0\}$.

\Needspace{12\baselineskip}
\subsection*{Idea of the construction of the tubes}
We start with Proposition~\ref{prop:transit}.
Let $\phi$ and $\phi_{g}$ be the attracting Fatou coordinates of $f$ and $g$,
and let $\psi$ be the repelling parametrization of $f$.
For $w$ in an attracting petal of $g$ with $\phi_{g}(w)=n^{2}-n\sigma$, we have
\[
  Q_{w,2n+1}(z)=L_{\sigma}(z)+o(1),\qquad
  L_{\sigma}(z)=\psi(\phi(z)+\sigma),
\]
uniformly for $z$ in compact subsets of $\Bf$ and for bounded $\sigma$.
Thus varying the initial value $w$ plays the same role here as varying the Lavaurs phase
in Milnor's construction \cite[pp.~28--30]{M14}.
Since $\psi$ is onto, we can choose $\sigma$ so that $L_{\sigma}(z)$ takes any prescribed value.
By Rouch\'e's theorem, we can therefore vary $w$ to make the first coordinate reach
any prescribed point after $2n+1$ iterates for all sufficiently large $n$.

In Section~\ref{sec:curve} we construct a Jordan curve $\Gamma$ surrounding $i$
and a horizontal strip $\mathcal{S}$ of phases for which a parabolic passage gives
escape on the whole curve.
Let $V$ be the bounded component of $\C\setminus\Gamma$.
The idea is to use a first parabolic passage followed by a wait to reach $V$,
and a second passage to obtain escape on $\Gamma$.
More precisely, for $z$ near $z_{*}$ and a suitable time $N_{n}$, we construct an inverse branch
of $w\mapsto y=Q_{w,N_{n}}(z)$ defined near $\overline{V}$ and depending holomorphically on $z$.
The images of $V$ and $\Gamma$ under this branch are $\mathcal{T}_{n}(z)$ and its boundary,
respectively (Figure~\ref{fig:proof}).
\InsertFigure{proof}

The difficulty is to match the phases of the two passages.
In Section~\ref{sec:separate}, after complex conjugation if necessary, we choose a phase $\sigma_{*}$
such that $L_{\sigma_{*}}(z_{*})=-1$ and wait near the repelling fixed point $-1$ between the two passages.
After $2n+1$ iterates and another $K_{n}=m^{2}-(n+1)^{2}$ iterates,
the Fatou coordinate of the second variable is
\[
  m^{2}-n\sigma=m^{2}-ms,\qquad s=\frac{n}{m}\,\sigma.
\]
By choosing the waiting time, we can thus keep the second phase $s$ in a fixed compact
subset of $\mathcal{S}$ for all $\sigma$ near $\sigma_{*}$.
We pull $y\in\overline{V}$ back $K_{n}$ steps to a point tending uniformly to $-1$
and adjust the first phase to reach this point.
This gives the desired inverse branch with $N_{n}=2n+1+K_{n}$.
Finally, we continue the repelling fixed point $-1$ to an invariant graph $r(u)\in J_{u}$
over an attracting petal of $g$.
Since $f(i)=-1$, we can choose $y_{n}(z)$ near $i$ so that one more iterate takes
the corresponding point to this graph (Figure~\ref{fig:dyn-timeline}).
By Proposition~\ref{prop:components}, the initial point $(z,\gamma_{n}(z))$ belongs to $X$.
\InsertFigure{dyn-timeline}

\Needspace{10\baselineskip}
\subsection*{Unfinished business}
By Proposition~\ref{prop:components}, the common boundary $X$ contains $K(f)\times\{0\}$.
The Main Theorem shows that $X$ is not locally connected at any point of $\Bf\times\{0\}$.
Since $P$ maps $J(f)\times\{0\}$ onto itself, no point of this set ever enters $\Bf\times\{0\}$.

Recall that the topologist's comb is locally connected at the point where the limiting tooth
meets the base, although it is not locally connected at any other point of that tooth.
This suggests the following question.

\begin{question}
At which points of $J(f)\times\{0\}$ is $X$ locally connected?
In particular, is $X$ locally connected at the origin?
\end{question}

\Needspace{6\baselineskip}
\subsection*{Acknowledgements}

The author thanks his advisor, Xiaoguang Wang, for first suggesting
that the construction of Astorg, Buff, Dujardin, Peters and Raissy \cite{ABDPR}
might lead to Fatou components with non-locally connected boundaries.
Wang also suggested adapting Milnor's argument in \cite{M14} to this setting.
Our proof is based on these two suggestions.

\renewcommand{\theequation}{\thesection.\arabic{equation}}
\section{Construction of the Fatou components}\label{sec:construction}

We construct two distinct bounded Fatou components $\Om_{+}$ and $\Om_{-}$ and show that
\[
  P(\Om_{\pm})=\Om_{\pm},\quad \prw(\Om_{\pm})\subset\Bg,\quad
  (0,0)\in\partial\Om_{\pm}.
\]
We shall strengthen all three assertions in Section~\ref{sec:invariance}.

For small $w>0$, the two roots of $z^{2}+\pi^{2} w/4=0$ lie on opposite sides of the real axis.
We choose two families of disks, one near each root, such that $f_{w}$ maps each
disk in the fiber over $w$ into the corresponding disk over $g(w)$.
These disks shrink to the origin under iteration.
Writing $(z_{j},w_{j})=P^{j}(z,w)$, we distinguish the two Fatou components containing these families
by the sign of $\Ip z_{j}$ for large $j$.

For positive quantities $A$ and $B$, we write $A\asymp B$ if both $A/B$ and $B/A$ are uniformly bounded.

Figure~\ref{fig:portrait} shows the critical orbits of $f$ and $g$, which are conjugate by $z\mapsto-z$.
Note that $-1$ is a repelling fixed point of $f$ with multiplier $f'(-1)=2$.
We shall use this fact in Section~\ref{sec:separate}.

\InsertFigure{portrait}

\subsection{The Fatou coordinate of \texorpdfstring{$g$}{g}}\label{sec:base}

To keep track of the time an orbit spends near the origin, we use the coordinate $\tau=\phi_{g}(w)$,
where $\phi_{g}:\Bg\rightarrow\C$ is the attracting Fatou coordinate of $g$ normalized by
\begin{equation}\label{eq:base-fatou}
  \phi_{g}\circ g=\phi_{g}+1,\quad \phi_{g}(w)=\frac{1}{w}+o(1)
    \quad\text{as }\Rp(1/w)\rightarrow+\infty.
\end{equation}
For $R$ sufficiently large, $\phi_{g}$ is univalent on the attracting petal
$\{w:\Rp(1/w)>R\}$ (see \cite[Theorem~2.1.1]{Zin}).
By \eqref{eq:base-fatou} and Rouch\'e's theorem, its image contains a right half-plane.

Since the coefficient of $z^{3}$ in $-g(-z)$ is one, the logarithmic term vanishes.
Thus $\phi_{g}(w)=1/w+O(w)$ by \cite[proof of Proposition~2.1.3]{Zin}.

For $\Rp\tau$ sufficiently large, let $w(\tau)=\phi_{g}^{-1}(\tau)$ be the inverse branch
taking values in this petal. Then $g(w(\tau))=w(\tau+1)$.
Since $\tau=1/w(\tau)+O(w(\tau))$, we have $w(\tau)\sim 1/\tau$ and hence
\begin{equation}\label{eq:inverse-base}
  \frac{1}{\phi_{g}^{-1}(\tau)}=\tau+O(1/x),
    \quad x=\Rp\tau\longrightarrow+\infty,
\end{equation}
uniformly in $\Ip\tau$.
Since $g$ has real coefficients, $\phi_{g}$ and its inverse branch $w$
commute with complex conjugation by uniqueness in \eqref{eq:base-fatou}.

Every orbit in $\Bg$ eventually enters the petal.
By compactness and the forward invariance of the petal, we have $g^{m}(u)=w(\phi_{g}(u)+m)$
for all $u$ in any given compact subset of $\Bg$ and all sufficiently large $m$.
Throughout the paper we choose the branch of the square root that is positive on the positive real axis.

For an orbit starting at $w(\tau)$, we denote the composition of the first $m$ fiber maps by $F_{\tau}^{m}$.
More precisely,
\[
  \begin{aligned}
    F_{\tau}(z)&=f_{w(\tau)}(z)=f(z)+\frac{\pi^{2}}{4}w(\tau),\\
    F_{\tau}^{m}&=Q_{w(\tau),m}=F_{\tau+m-1}\circ\cdots\circ F_{\tau}.
  \end{aligned}
\]
We set $F_{\tau}^{0}=\mathrm{id}_{\C}$.
Since each iterate of $g$ adds one to $\tau$, we have
$F_{\tau}^{m+\ell}=F_{\tau+m}^{\,\ell}\circ F_{\tau}^{m}$.

\subsection{The moving disks and the \texorpdfstring{$q$}{q}-coordinate}\label{sec:disks}
The displacement in the fiber over $w$ is $f_{w}(z)-z=z^{2}+\pi^{2} w/4+z^{3}$.
The first two terms cancel at $z=\pm(\pi i/2)\sqrt{w}$.
Both the cubic term and the motion of the roots from $w$ to $g(w)$ contribute at order $w^{3/2}$.
To cancel these contributions, we follow \cite[Lemma~2.1, p.~275]{ABDPR} and set
\[
  c_{1}=\frac{\pi i}{2},\quad c_{2}=\frac{\pi^{2}}{8}-\frac{1}{4},\quad
  \zeta^{\pm}(w)=\pm c_{1}\sqrt{w}+c_{2}w.
\]
Then
\begin{equation}\label{eq:approx}
  f_{w}(\zeta^{\pm}(w))=\zeta^{\pm}(g(w))+O(w^{2}).
\end{equation}
Indeed, $\sqrt{g(w)}=\sqrt{w}-\tfrac{1}{2} w^{3/2}+O(w^{5/2})$.
The coefficients of $w$ and $w^{3/2}$ in the difference vanish since $c_{1}^{2}=-\pi^{2}/4$
and $2c_{2}+c_{1}^{2}=-1/2$.

To choose the disks, we first fix $w>0$ and put $a=\pi\sqrt{w}/2$.
Using the first two terms of the displacement as the velocity, we obtain the differential
equation $\dot z=z^{2}+a^{2}$ (see \cite[pp.~4--5]{Ou}).
Along each nonconstant solution, the ratio $|z-ia|/|z+ia|$ is constant,
as we shall see in Section~\ref{sec:passage-time}.
Thus the trajectories lie on Apollonius circles or, when the ratio is one, on the real axis.

We now replace $\pm ia$ by the moving points $\zeta^{\pm}(w)$.
For $\Rp(1/w)>2$, the M\"obius map
\begin{equation}\label{eq:q}
  q=q_{w}(z)=\frac{z-\zeta^{+}(w)}{z-\zeta^{-}(w)}
\end{equation}
sends $\zeta^{+}(w)$ to $0$ and $\zeta^{-}(w)$ to $\infty$.
Its inverse is
\begin{equation}\label{eq:inverse}
  z=c_{2}w+c_{1}\sqrt{w}\,\frac{1+q}{1-q}.
\end{equation}
In these coordinates a M\"obius map taking $\zeta^{\pm}(w)$ to $\zeta^{\pm}(g(w))$ acts by multiplication.
For small $w>0$, the map $q_{g(w)}\circ f_{w}\circ q_{w}^{-1}$ is close to the
rotation $q\mapsto e^{\pi i\sqrt{w}}q$ on each fixed disk $|q|\leqslant\rho<1$ (Lemma~\ref{lem:mobius}).
This leads us to define, for $0<\rho<1$,
\[
  D_{w}^{\pm}(\rho)=
  \{z:|z-\zeta^{\pm}(w)|<\rho\,|z-\zeta^{\mp}(w)|\}.
\]
Thus $D_{w}^{+}(\rho)$ corresponds to $|q|<\rho$ and $D_{w}^{-}(\rho)$ to $|q|>1/\rho$.
For $w>0$ the points $\zeta^{\pm}(w)$ are conjugate, so $|q_{w}(z)|<1$ if and only if $\Ip z>0$.

The Cayley map $q\mapsto(1+q)/(1-q)$ sends the circle $|q|=\rho$ to a circle symmetric about the real axis.
Its intersections with that axis are the images of $\pm\rho$.
Thus a diameter of $D_{w}^{+}(\rho)$ has endpoints
\[
  c_{2}w+c_{1}\sqrt{w}\,\frac{1-\rho}{1+\rho},
    \quad
  c_{2}w+c_{1}\sqrt{w}\,\frac{1+\rho}{1-\rho}.
\]
Replacing $q$ by $1/q$ changes the sign of the Cayley map and gives the corresponding
diameter of $D_{w}^{-}(\rho)$.

To compare $q_{g(w)}(f_{w}(z))$ with $q_{w}(z)$, we first let the two marked points
$\zeta^{\pm}(w)$ move with $z$ under $f_{w}$.
We then replace $f_{w}(\zeta^{\pm}(w))$ by $\zeta^{\pm}(g(w))$.
By \eqref{eq:approx}, this moves each point by $O(|w|^{2})$, whereas the distance
between the two points is of order $|w|^{1/2}$.

On each fixed disk $|q|\leqslant\rho<1$, the error in the following estimate is $O(|w|^{3/2})$.
This bound is summable along orbits with $w_{n}\sim 1/n$.
In Section~\ref{sec:transit}, $q$ may approach $1$, so we keep track of the
dependence of the error on $|1-q|$.

\Needspace{9\baselineskip}
\begin{lemma}\label{lem:mobius}
Write $w'=g(w)$, $q=q_{w}(z)$ and $q'=q_{w'}(f_{w}(z))$.
For $\Rp(1/w)>2$ and $|w|$ sufficiently small, we have
\begin{equation}\label{eq:lift}
  q'=e^{\pi i\sqrt{w}}q+
  O\left(\frac{|w|^{3/2}}{|1-q|^{2}}\right)
\end{equation}
whenever $|q|\leqslant 2$ and $|1-q|\geqslant B_{0}|w|^{1/2}$, where $B_{0}$ is a
sufficiently large absolute constant.
\end{lemma}

\begin{proof}
Write $\zeta^{\pm}=\zeta^{\pm}(w)$ and $\varepsilon=\sqrt{w}$.
By \eqref{eq:inverse}, $|z|\leqslant C|\varepsilon|/|1-q|\leqslant C/B_{0}$.

In \cite[p.~283, Steps~2.1--2.2]{ABDPR}, the authors define a holomorphic function $u$
on a fixed bidisk about $(0,0)$ and show that
\[
  2\pi i u(z,\varepsilon)=2c_{1}\varepsilon-2c_{1}(1-a)\varepsilon z
    +O(\varepsilon z^{2})+O(\varepsilon^{3}).
\]
For $B_{0}$ sufficiently large and $|w|$ sufficiently small, $(z,\varepsilon)$ lies in this bidisk.
Here the coefficient $a$ of $z^{3}$ in $f$ is $1$ and $2c_{1}=\pi i$.
In our notation, this means that
\[
  \widetilde q:=\frac{f_{w}(z)-f_{w}(\zeta^{+})}{f_{w}(z)-f_{w}(\zeta^{-})}
    =q\,e^{2\pi i u(z,\varepsilon)}
    =e^{\pi i\sqrt{w}}q+O\bigl(|\varepsilon||z|^{2}+|\varepsilon|^{3}\bigr).
\]

In \cite[p.~285, Steps~3.1--3.2]{ABDPR}, the authors give an explicit formula for the
M\"obius map $\mu=\mu_{2}\circ\mu_{1}^{-1}$ relating the two pairs of marked points.
It follows from their formula that $\mu(\xi)=\xi+O(|\varepsilon|^{3})$ uniformly on bounded sets.
In our notation, this means that $q'=\mu(\widetilde q)$, where
\[
  \mu_{1}(\xi)=\frac{\xi-f_{w}(\zeta^{+})}{\xi-f_{w}(\zeta^{-})},
  \quad
  \mu_{2}(\xi)=\frac{\xi-\zeta^{+}(w')}{\xi-\zeta^{-}(w')}.
\]
Indeed, $\widetilde q=\mu_{1}(f_{w}(z))$ and $q'=\mu_{2}(f_{w}(z))$.
Since $\widetilde q$ is bounded, we have $q'=\widetilde q+O(|\varepsilon|^{3})$.

The bound on $|z|$ gives $|\varepsilon||z|^{2}\leqslant C^{2}|\varepsilon|^{3}/|1-q|^{2}$.
Since $|1-q|\leqslant 3$, the term $O(|\varepsilon|^{3})$ is also
$O(|\varepsilon|^{3}/|1-q|^{2})$. This proves \eqref{eq:lift}.
\end{proof}

\begin{remark}
Let $w_{j}=g^{j}(w)$ with $w\in\Bg$.
By \eqref{eq:inverse-base}, $w_{j}=1/j+O(j^{-2})$, so that $\Ip\sqrt{w_{j}}=O(j^{-3/2})$
and $\Rp\sqrt{w_{j}}\sim j^{-1/2}$.
For $j_{0}$ sufficiently large, consider the partial products
$\prod_{j=j_{0}}^{n} e^{\pi i\sqrt{w_{j}}}$ of the multipliers.
Their moduli converge to a positive limit.
The angular increments $\pi\Rp\sqrt{w_{j}}$ tend to zero, but their sum diverges.
Thus, like the spirals in Figure~\ref{fig:spirals}, the partial products accumulate on an entire circle.

In this section we use \eqref{eq:lift} to estimate $|q|$ inside the unit disk (Figure~\ref{fig:qtrajectory}).
In Section~\ref{sec:transit} we shall use the same estimate to control the argument
of $q$ on both sides of the unit circle.
\end{remark}

\InsertFigure{qtrajectory}
\Needspace*{10\baselineskip}

\subsection{Two forward invariant domains}
We wish to choose the radii in Figure~\ref{fig:qtrajectory} so that $f_{w}$ maps the closure of $D$ into $D'$.
For $w>0$, multiplication by $e^{\pi i\sqrt{w}}$ preserves $|q|$.
To compensate for the error term, we allow the radius in the $q$-plane to increase to a fixed $r_{0}\in(0,1)$.

Write $\tau=x+iy$, $w=w(\tau)$ and $w'=w(\tau+1)$.
For $|q|\leqslant r_{0}$ we have $|1-q|\geqslant 1-r_{0}$.
Since $|w|\leqslant 2/x$ for large $x$ by \eqref{eq:inverse-base},
Lemma~\ref{lem:mobius} applies throughout this disk and gives
\[
  |q'|\leqslant e^{-\pi\Ip\sqrt{w}}|q|+O_{r_{0}}(x^{-3/2}).
\]
The factor $e^{-\pi\Ip\sqrt{w}}$ is greater than one exactly when $y>0$.
On $\D(\tau,x/2)$ we have $\Rp\xi>x/2$, so $|\sqrt{w(\xi)}|=O(x^{-1/2})$.
By Cauchy's estimate on this disk, the derivative of $\xi\mapsto\sqrt{w(\xi)}$ at $\tau$ is $O(x^{-3/2})$.
For $y>0$, we integrate along the vertical segment from $x$ to $x+iy$.
With $y_{+}=\max(y,0)$, we thus have $\Ip\sqrt{w}\geqslant -C y_{+}x^{-3/2}$ for all $y$.
Together with $|\sqrt{w}|=O(x^{-1/2})$, this gives, uniformly in $y$,
\[
  |q'|\leqslant |q|+C_{r_{0}}\frac{1+y_{+}}{x^{3/2}}
    \quad (|q|\leqslant r_{0}).
\]

\Needspace{10\baselineskip}
Since each iterate adds one to $x$ and leaves $y$ unchanged, the sum of the upper bounds
for the increase in $|q|$ is
\[
  C_{r_{0}}(1+y_{+})\sum_{j\geqslant 0}(x+j)^{-3/2}
    \asymp \frac{1+y_{+}}{\sqrt{x}}.
\]
This suggests choosing the initial radius smaller than $r_{0}$ by a quantity of this order.
For $A>0$, let
\[
  r(\tau)=r_{0}-\frac{A(1+y_{+})}{\sqrt{x}}.
\]
To ensure that $r_{0}/2<r(\tau)<r_{0}$, we restrict $\tau$ to the domain
\[
  \Sigma=\{\tau=x+iy:x>R,\quad r(\tau)>r_{0}/2\}.
\]
For $x>R>(2A/r_{0})^{2}$, we have $\tau\in\Sigma$ if and only if
$y<r_{0}\sqrt{x}/(2A)-1$.
Thus each horizontal line intersects $\Sigma$ in a ray extending to the right (Figure~\ref{fig:sigma}).

\InsertFigure{sigma}

\begin{lemma}\label{lem:trap}
Let $A$ be sufficiently large and let $R$ be sufficiently large depending on $A$.
Then $\Sigma+1\subset\Sigma$.
Moreover, for every $\tau\in\Sigma$, writing $w=w(\tau)$ and $w'=w(\tau+1)$, we have
\[
  f_{w}\big(\overline{D_{w}^{+}(r(\tau))}\big)
  \subset D_{w'}^{+}(r(\tau+1)).
\]
\end{lemma}

\begin{proof}
Since $r(\tau+1)>r(\tau)$, we have $\Sigma+1\subset\Sigma$.

Write $q=q_{w}(z)$ and $q'=q_{w'}(f_{w}(z))$.
By the definition of the disks, the desired inclusion amounts to showing that
\[
  |q|\leqslant r(\tau)\quad\Longrightarrow\quad |q'|<r(\tau+1).
\]
Suppose that $|q|\leqslant r(\tau)$.
Since $r(\tau)<r_{0}$, the preceding estimate gives
$|q'|-|q|\leqslant C_{r_{0}}(1+y_{+})x^{-3/2}$.
On the other hand,
\[
  r(\tau+1)-r(\tau)
    = A(1+y_{+})\left(\frac{1}{\sqrt{x}}-\frac{1}{\sqrt{x+1}}\right)
    \sim \frac{A(1+y_{+})}{2x^{3/2}}
\]
uniformly in $y$.
Taking $A>2C_{r_{0}}$ and then $R$ sufficiently large, we obtain
$|q'|-|q|<r(\tau+1)-r(\tau)$, as required.
\end{proof}

We now fix $r_{0}=1/3$ and define
\[
  U_{+}=\bigcup_{\tau\in\Sigma}
  \bigl(D_{w(\tau)}^{+}(r(\tau))\times\{w(\tau)\}\bigr),
    \quad U_{-}=\sig(U_{+}),
\]
where $\sig(z,w)=(\overline{z},\overline{w})$.

\begin{proposition}\label{prop:domains}
The sets $U_{+}$ and $U_{-}$ are disjoint domains satisfying $P(U_{\pm})\subset U_{\pm}$.
The iterates $P^{n}$ converge uniformly to $(0,0)$ on $U_{+}\cup U_{-}$.
In particular, both domains lie in the Fatou set of $P$.
\end{proposition}

\begin{proof}
The set $U_{+}$ is open since $w(\tau)$ is univalent and the disks vary continuously with $\tau$.
Clearly, $\Sigma$ is connected.
The graph of $\zeta^{+}$ over $w(\Sigma)$ is connected and meets every disk in the union,
so $U_{+}$ is also connected.
By Lemma~\ref{lem:trap}, we have $P(U_{+})\subset U_{+}$.
The same conclusions hold for $U_{-}$ by complex conjugation.
Since $\zeta^{+}(\overline{w})=\overline{\zeta^{-}(w)}$, each $(z,w)\in U_{\pm}$
satisfies $z\in D_{w}^{\pm}(1/3)$.
The two disks are disjoint since they correspond to $|q|<1/3$ and $|q|>3$, respectively.

For $(z,w(\tau))\in U_{+}$, we have $|q_{w_{n}}(z_{n})|<r(\tau+n)<1/3$.
It follows from \eqref{eq:inverse-base} and \eqref{eq:inverse} that
\[
  |w_{n}|=O((x+n)^{-1}),\quad |z_{n}|=O((x+n)^{-1/2}).
\]
Since $x>R$, we have uniform convergence on $U_{+}$ and hence on $U_{-}$.
\end{proof}

\Needspace{8\baselineskip}
\subsection{The Fatou components \texorpdfstring{$\Om_{+}$ and $\Om_{-}$}{\unichar{937}\unichar{8330} and \unichar{937}\unichar{8331}}}
Let $\Om_{+}$ and $\Om_{-}$ be the Fatou components containing $U_{+}$ and $U_{-}$, respectively.
The disjointness of $U_{+}$ and $U_{-}$ alone does not imply that $\Om_{+}$ and $\Om_{-}$ are distinct.
We first show that $P$ maps each component onto itself.

\begin{proposition}\label{prop:full}
Both components lie in $\D(0,4)\times\D(0,4)$ and have the origin on their boundaries.
Moreover,
\[
  P(\Om_{\pm})=\Om_{\pm},\quad \prw(\Om_{\pm})\subset\Bg.
\]
On each component, $P^{n}\rightarrow(0,0)$ and $w_{n}=1/n+O(n^{-2})$ locally uniformly.
\end{proposition}

\begin{proof}
We consider $\Om_{+}$.
By Proposition~\ref{prop:domains}, any subsequential limit of the iterates on
$\Om_{+}$ is equal to $(0,0)$ on $U_{+}$, and hence on $\Om_{+}$ by the identity theorem.
By normality, $P^{n}\rightarrow(0,0)$ locally uniformly on $\Om_{+}$.
In particular, $\Om_{+}$ is disjoint from the invariant line at infinity.

Put $M=\|(z,w)\|=\max\{|z|,|w|\}$.
The cubic part $(z^{3},w^{3})$ of $P$ has norm $M^{3}$ and the remaining terms
have norm at most $M^{2}+(1+\pi^{2}/4)M$.
Thus the reverse triangle inequality gives
\begin{equation}\label{eq:escape}
  \|P(z,w)\|\geqslant M^{3}-M^{2}-\left(1+\frac{\pi^{2}}{4}\right)M>8M
    \quad (M\geqslant 4).
\end{equation}
Hence every point outside the bidisk escapes, proving the desired bound on $\Om_{+}$.

Since $P$ is regular, its Fatou set is completely invariant and $P$ maps each Fatou
component onto a Fatou component.
As $P(U_{+})\subset U_{+}$, the components $P(\Om_{+})$ and $\Om_{+}$ meet and hence coincide.

The projection $\prw(\Om_{+})$ is open and lies in $K(g)$ since $g^{n}(w)\rightarrow 0$
for every $w\in\prw(\Om_{+})$.
Thus $\prw(\Om_{+})\subset\Int K(g)=\Bg$.
In particular, $\Om_{+}$ is disjoint from the line $w=0$.
The points $(\zeta^{+}(w),w)$ in $U_{+}$ tend to $(0,0)$ as $w\rightarrow 0^{+}$,
so $(0,0)\in\partial\Om_{+}$.

By \eqref{eq:inverse-base}, we have
\mbox{$1/w_{n}=n+\phi_{g}(w)+O(1/n)$} locally uniformly.
This gives the estimate for $w_{n}$.
The result for $\Om_{-}$ follows by complex conjugation.
\end{proof}

\begin{proposition}\label{prop:limits}
On each compact subset of $\Om_{+}$ (resp.\ $\Om_{-}$), we have $\Ip z_{n}>0$ (resp.\ $\Ip z_{n}<0$)
for all sufficiently large $n$.
In particular, the Fatou components $\Om_{+}$ and $\Om_{-}$ are distinct.
\end{proposition}

\begin{proof}
Let $K$ be a compact subset of either component.
Suppose that for arbitrarily large $N$ there is a point of $K$ for which $z_{N}\in\R$.
Starting from $z_{N}$, consider the real orbit
\[
  u_{N}=z_{N},\quad
  u_{n+1}=f(u_{n})+\frac{\pi^{2}}{4n},\quad
  s_{n}=u_{n+1}-u_{n}.
\]
We shall show that $(z_{n})$ shadows $(u_{n})$ until the latter leaves a small neighborhood of the origin.

By Proposition~\ref{prop:full}, we have $w_{n}=1/n+O_{K}(n^{-2})=1/(n+1)+O_{K}(n^{-2})$.
Hence $f_{w_{n}}(u_{n})=u_{n+1}+O_{K}(n^{-2})$ and $f_{w_{n}}(u_{n+1})=u_{n+2}+O_{K}(n^{-2})$.
Thus $(u_{n})$ and $(u_{n+1})$ are pseudo-orbits for the same sequence of maps $(f_{w_{n}})$.
As long as $|u_{n}|\leqslant 1/4$, we have
\[
  s_{n}=u_{n}^{2}(1+u_{n})+\frac{\pi^{2}}{4n}
    \geqslant\frac{\pi^{2}}{4n}.
\]
In particular, $n^{-2}=O(s_{n}^{2})$.
Since $f'(u)\geqslant 2/3$ for all $u\in\R$, we also have
\[
  s_{n+1}
    =f(u_{n+1})-f(u_{n})-\frac{\pi^{2}}{4n(n+1)}
    \geqslant\left(\frac{2}{3}-\frac{1}{n+1}\right)s_{n}
    \geqslant\frac{s_{n}}{2}
\]
for all sufficiently large $n$.

In the affine coordinates $L_{n}(t)=u_{n}+s_{n}t$, the two pseudo-orbits correspond to $0$ and $1$.
By Taylor's formula, uniformly for $|t|\leqslant 1$,
\begin{align*}
  f_{w_{n}}(u_{n}+s_{n}t)
  &=(1-t)f_{w_{n}}(u_{n})+t f_{w_{n}}(u_{n+1})+O(s_{n}^{2})\\
  &=u_{n+1}+s_{n+1}t+O_{K}(s_{n}^{2}).
\end{align*}
Since $s_{n+1}\geqslant s_{n}/2$, this gives
$L_{n+1}^{-1}\circ f_{w_{n}}\circ L_{n}(t)=t+O_{K}(s_{n})$.
Writing $z_{n}=L_{n}(t_{n})$, we obtain
\[
  |t_{n+1}-t_{n}|\leqslant C_{K}s_{n}
    \quad\text{whenever } |t_{n}|\leqslant 1.
\]

Choose $\delta>0$ sufficiently small that $3C_{K}\delta<1$.
By Proposition~\ref{prop:full}, we may choose $N$ as above so large
that $|z_{n}|<\delta/2$ on $K$ for all $n\geqslant N$ and $1/N<\delta^{2}$.
Let $m$ be the first integer for which $u_{m}\geqslant\delta$.
Such an integer exists since $s_{n}\geqslant\pi^{2}/(4n)$ as long as $-\delta/2<u_{n}<\delta$.
Moreover, $s_{m-1}=O(\delta^{2})$, so that $u_{m}=\delta+O(\delta^{2})$ and $s_{m}=O(\delta^{2})$.
Since $t_{N}=0$, we obtain inductively, for $N\leqslant j\leqslant m$,
\[
  |t_{j}|\leqslant C_{K}\sum_{n=N}^{j-1}s_{n}
    =C_{K}(u_{j}-u_{N})\leqslant 3C_{K}\delta<1.
\]
In particular, $z_{m}=u_{m}+O(s_{m})=\delta+O(\delta^{2})$, contrary to $|z_{m}|<\delta/2$.

For small $w>0$, the orbit of $(\zeta^{+}(w),w)$ satisfies $\Ip z_{n}>0$ for all $n$,
since $w_{n}>0$ and $|q_{w_{n}}(z_{n})|<1$.
If $K\subset\Om_{+}$, we enlarge $K$ to a connected compact subset of $\Om_{+}$ containing this point.
For all sufficiently large $n$, $\Ip z_{n}$ has constant sign on this larger set
and is therefore positive on $K$.
By complex conjugation we obtain the opposite sign on compact subsets of $\Om_{-}$.
In particular, $\Om_{+}\ne\Om_{-}$.
\end{proof}

\section{Complete invariance and the common boundary}\label{sec:invariance}

We now show that both components are completely invariant and project onto all of $\Bg$.
We then prove that their boundaries coincide and contain $K(f)\times\{0\}$.

By Proposition~\ref{prop:full}, $P(\Om_{+})=\Om_{+}$.
Each component of $P^{-1}(\Om_{+})$ is a Fatou component that maps onto $\Om_{+}$
and hence meets $P^{-1}(U_{+})$.
It therefore suffices to show that $P^{-1}(U_{+})\subset\Om_{+}$.

Fix $(z,u)\in P^{-1}(U_{+})$.
Since $P(U_{+})\subset U_{+}$, we have $(z,u)\in P^{-m}(U_{+})$ for every $m\geqslant 1$.
Let $C$ be the component of $P^{-m}(U_{+})$ containing $(z,u)$.
In the proof of Proposition~\ref{prop:invariance}, we shall show that for large $m$
there is a fiber in which $C$ meets $\Om_{+}$.
Since $C$ lies in the Fatou set, this gives $C\subset\Om_{+}$.

We first show that for every compact set $K\Subset\Bf$ there are points $v$ arbitrarily close to zero
such that $K\times\{v\}\subset\Om_{+}$.

\subsection{Enlarging the disks}
The disks constructed in Section~\ref{sec:construction} shrink to the origin as $w\rightarrow 0$.
To capture a given compact subset of $\Bf$ after a fixed number of iterates, we shall enlarge
these disks so that they have a non-degenerate limit in the $z$-plane.

In Section~\ref{sec:construction} we controlled the possible expansion in the $q$-coordinate.
For $w>0$ the multiplier $e^{\pi i\sqrt{w}}$ in \eqref{eq:lift} has modulus one,
whereas for $\Ip w>0$ its modulus is less than one.
To make use of this contraction, we take the initial Fatou coordinate of $g$ to be $T-iT$,
where $T$ is a large positive real parameter (Figure~\ref{fig:sigma}).
Put
\[
  u_{T}=w(T-iT),\quad w_{j}=g^{j}(u_{T})=w(T+j-iT).
\]
As $T\rightarrow+\infty$, we have $u_{T}\sim(1+i)/(2T)$.
For fixed $T$, the real part of $\phi_{g}(w_{j})$ increases by one at each step,
while its imaginary part remains equal to $-T$ (Figure~\ref{fig:tilted}).

For $0\leqslant j\leqslant T$, \eqref{eq:inverse-base} gives
\[
  \frac{1}{w_{j}}=T+j-iT+O(1/T),\quad
  |w_{j}|\asymp T^{-1},\quad
  \Ip\sqrt{w_{j}}\asymp T^{-1/2}.
\]
In particular, for some $\kappa>0$ independent of $j$ and $T$,
\[
  |e^{\pi i\sqrt{w_{j}}}|
    =e^{-\pi\Ip\sqrt{w_{j}}}\leqslant 1-\kappa/\sqrt{T}.
\]

\InsertFigure{tilted}

We can now allow the radius of the disk in the $q$-plane to tend to one.
Indeed, near $|q|=1$ the leading term $e^{\pi i\sqrt{w_{j}}}q$ decreases the modulus
by an amount of order $T^{-1/2}$.
The error term is $O(T^{-3/2}/|1-q|^{2})$ and is therefore bounded
by $C/(B^{2}\sqrt{T})$ whenever $|1-q|\geqslant B/\sqrt{T}$.
For $B$ sufficiently large, the modulus continues to decrease until the orbit enters $U_{+}$.

\Needspace{11\baselineskip}
\begin{lemma}\label{lem:wide}
Let $B$ be a sufficiently large constant and set $\rho_{T}=1-B/\sqrt{T}$.
For all sufficiently large $T$ and all integers $0\leqslant j\leqslant T/2$, we have
\[
  D_{w_{j}}^{+}(\rho_{T})\times\{w_{j}\}\subset\Om_{+}.
\]
The orbit of every point in this disk enters $U_{+}$ within $O(\sqrt{T})$ iterates.

Moreover, for each fixed integer $j\geqslant 0$, as $T\rightarrow+\infty$ we have
\begin{equation}\label{eq:limit-disk}
  D_{w_{j}}^{+}(\rho_{T})\longrightarrow D_{*}=\D(b_{*},|b_{*}|),
    \quad b_{*}=\frac{c_{1}}{B\sqrt{1-i}},
\end{equation}
with convergence of the centers and radii.
\end{lemma}

\begin{proof}
Since $T+j-iT\in\Sigma$ and $r(T+j-iT)>1/6$ for every $j\geqslant 0$, it suffices to show
that the orbit enters $|q|<1/6$.
For $|q|\leqslant\rho_{T}$, we have $|1-q|\geqslant B/\sqrt{T}$.
Choose $B$ so large that $B/\sqrt{T}\geqslant B_{0}|w_{j}|^{1/2}$ for $0\leqslant j\leqslant T$.
In this range, \eqref{eq:lift} gives
\[
  |q'|\leqslant\left(1-\frac{\kappa}{\sqrt{T}}\right)|q|
    +\frac{C}{B^{2}\sqrt{T}}.
\]
Increase $B$ so that $C/B^{2}<\kappa/12$.
As long as $1/6\leqslant |q|\leqslant\rho_{T}$, we obtain
\[
  |q'|\leqslant |q|-\frac{\kappa}{12\sqrt{T}}.
\]
Thus $|q|$ falls below $1/6$ in at most $12\sqrt{T}/\kappa+1$ iterates.
For large $T$ this is less than $T/2$, so the estimate applies throughout if $j\leqslant T/2$.

Since every point of the disk eventually enters $U_{+}$, the entire disk lies in the Fatou set
by backward invariance.
The disk is connected and contains $(\zeta^{+}(w_{j}),w_{j})\in U_{+}$, so it lies in $\Om_{+}$.

Now fix $j\geqslant 0$ and let $T\rightarrow+\infty$.
By \eqref{eq:inverse-base}, we have
\[
  \frac{1}{Tw_{j}}=1-i+\frac{j}{T}+O(T^{-2}),
  \quad\text{so that}\quad
  \sqrt{T}\sqrt{w_{j}}\longrightarrow\frac{1}{\sqrt{1-i}}.
\]
Recall from Section~\ref{sec:disks} that the images of $q=-\rho_{T}$ and $q=\rho_{T}$
under \eqref{eq:inverse} are the endpoints of a diameter of $D_{w_{j}}^{+}(\rho_{T})$.
Since $\rho_{T}=1-B/\sqrt{T}$, the first endpoint satisfies
\[
  c_{2}w_{j}+c_{1}\sqrt{w_{j}}\frac{B}{2\sqrt{T}-B}\longrightarrow 0,
\]
while the second satisfies
\[
  c_{2}w_{j}+c_{1}\sqrt{w_{j}}\left(\frac{2\sqrt{T}}{B}-1\right)
  \longrightarrow\frac{2c_{1}}{B\sqrt{1-i}}=2b_{*}.
\]
Thus the center and radius tend to $b_{*}$ and $|b_{*}|$, respectively.
\end{proof}

Since $\arg b_{*}=5\pi/8$, we have $D_{*}\cap\R=(2\Rp b_{*},0)$.
Choose $y_{0}$ in this interval close enough to zero to lie in $\Bf$.

\begin{proposition}\label{prop:tilted-fiber}
For every compact set $K\Subset\Bf$,
\[
  K\times\{u_{T}\}\subset\Om_{+}
    \quad\text{for all sufficiently large }T.
\]
\end{proposition}

\begin{proof}
Enlarging $K$ if necessary, we may assume that $K$ is connected and contains $y_{0}$.
By \eqref{eq:inverse-base} and $f(z)=-g(-z)$, we have $f^{\ell}(z)\sim-1/\ell$
uniformly on $K$ as $\ell\rightarrow+\infty$.
Since $\Rp b_{*}<0$, it follows that $f^{\ell}(K)\Subset D_{*}$
for all sufficiently large $\ell$ (Figure~\ref{fig:tangent}).

\InsertFigure{tangent}

Fix such an $\ell$.
Since $Q_{u_{T},\ell}\rightarrow f^{\ell}$ uniformly on $K$ as $T\rightarrow+\infty$
and $f^{\ell}(K)\Subset D_{*}$, it follows from \eqref{eq:limit-disk} that for all large $T$,
\[
  Q_{u_{T},\ell}(K)\subset D_{w_{\ell}}^{+}(\rho_{T}).
\]
By Lemma~\ref{lem:wide} with $j=\ell$, we have $P^{\ell}(K\times\{u_{T}\})\subset\Om_{+}$.
Hence $K\times\{u_{T}\}$ lies in the Fatou set.

The same convergence with $j=0$ gives $y_{0}\in D_{u_{T}}^{+}(\rho_{T})$ for large $T$.
Hence by Lemma~\ref{lem:wide}, we have $(y_{0},u_{T})\in\Om_{+}$.
Since $K$ is connected and contains $y_{0}$, it follows that $K\times\{u_{T}\}\subset\Om_{+}$.
\end{proof}

\Needspace{8\baselineskip}
\begin{remark}
\hypertarget{accessibility}{}Proposition~\ref{prop:tilted-fiber} also gives the
accessibility of the points of $\Bf\times\{0\}$ mentioned in the introduction.
Indeed, for $z\in\Bf$, applying it to $\{z,\overline{z}\}$ and using complex conjugation,
we see that the curves $T\mapsto(z,w(T\mp iT))$ lie in $\Om_{\pm}$, respectively,
for all sufficiently large $T$.
Both curves tend to $(z,0)$ as $T\rightarrow+\infty$.
In particular,
\[
  \Bf\times\{0\}\subset\partial\Om_{+}\cap\partial\Om_{-}.
\]
\end{remark}

\subsection{Complete invariance}

Let $C$ be the component of $P^{-m}(U_{+})$ considered at the beginning of this section.
To use Proposition~\ref{prop:tilted-fiber}, we need to show that $C$ meets the fiber
over $u_{T}$ for all large $T$.
The following lemma describes the projection of $C$ onto the $w$-plane in terms of $g$.

For a domain $D\subset\C^{2}$, write $D_{w}=\{z\in\C:(z,w)\in D\}$.

\begin{lemma}\label{lem:projection}
Suppose that $D_{w}$ is connected for every $w\in\prw(D)$.
If $C$ is a component of $P^{-m}(D)$, then $\prw(C)$ is a component of $g^{-m}(\prw(D))$.
\end{lemma}

\begin{proof}
For each $v\in\prw(C)$, the set $C_{v}$ is a union of components of $Q_{v,m}^{-1}(D_{g^{m}(v)})$.
Since $Q_{v,m}$ is open and proper, it maps each of these components onto $D_{g^{m}(v)}$.

Since $\prw(C)$ is open and connected, it remains to show that it is closed in $g^{-m}(\prw(D))$.
Let $v_{k}\in\prw(C)$ tend to $v\in g^{-m}(\prw(D))$ and fix $t\in D_{g^{m}(v)}$.
By openness of $D$, we have $t\in D_{g^{m}(v_{k})}$ for all large $k$.
Thus we can choose $z_{k}\in C_{v_{k}}$ with $P^{m}(z_{k},v_{k})=(t,g^{m}(v_{k}))$.
By properness of $P^{m}$, a subsequence of $(z_{k},v_{k})$ converges to a point $(z,v)\in P^{-m}(D)$.
Since $C$ is closed in $P^{-m}(D)$, we have $(z,v)\in C$.
\end{proof}

\begin{proposition}\label{prop:invariance}
The Fatou components $\Om_{+}$ and $\Om_{-}$ are completely invariant.
Moreover, $\prw(\Om_{+})=\prw(\Om_{-})=\Bg$.
\end{proposition}

\begin{proof}
Suppose that $P(z,u)\in U_{+}$.
Then $g(u)\in w(\Sigma)$ and $u\in\Bg$.
Join $u$ to $g(u)$ by an arc $\alpha$ in $\Bg$.
By compactness and the forward invariance of $w(\Sigma)$, we can choose $m\geqslant 1$
such that $g^{m}(\alpha)\subset w(\Sigma)$.
Since $P(U_{+})\subset U_{+}$, we have $(z,u)\in P^{-m}(U_{+})$.
Let $C$ be the component of $P^{-m}(U_{+})$ containing $(z,u)$.
By Lemma~\ref{lem:projection}, $\prw(C)$ is the component of $g^{-m}(w(\Sigma))$ containing $u$.
It therefore contains the connected set $\alpha\cup w(\Sigma)$.
In particular, $C$ meets the fiber over $u_{T}$ for all sufficiently large $T$.

Fix this $m$ and write $w_{m}=g^{m}(u_{T})$.
Since $y_{0}\in D_{*}$, Lemma~\ref{lem:wide} gives
\[
  (y_{0},w_{m})\in D_{w_{m}}^{+}(\rho_{T})\times\{w_{m}\}\subset\Om_{+}
\]
for all sufficiently large $T$.
As $\rho_{T}>1/3$, this disk also contains the image of $C\cap(\C\times\{u_{T}\})$ under $P^{m}$.
Let $E$ be a component of its preimage in the fiber over $u_{T}$ that meets $C$.
Since $Q_{u_{T},m}$ is open and proper, $P^{m}$ maps $E$ onto the disk.
In particular, $E$ contains a preimage of $(y_{0},w_{m})$.
Choose a compact neighborhood $K\Subset\Bf$ of $f^{-m}(y_{0})$.
Since the monic polynomials $Q_{u_{T},m}$ converge coefficientwise to $f^{m}$ as
$T\rightarrow+\infty$, all the roots of $Q_{u_{T},m}(Z)=y_{0}$ lie in $K$ for large $T$.
By Proposition~\ref{prop:tilted-fiber}, we have
\[
  Q_{u_{T},m}^{-1}(y_{0})\times\{u_{T}\}
  \subset K\times\{u_{T}\}\subset\Om_{+}.
\]
Thus $C\cup E$ is a connected subset of the Fatou set meeting $\Om_{+}$, so $(z,u)\in\Om_{+}$.
We have shown that $P^{-1}(U_{+})\subset\Om_{+}$.
By the argument at the beginning of this section, $P^{-1}(\Om_{+})=\Om_{+}$.

Finally, given $u\in\Bg$, choose $m$ such that $g^{m}(u)\in w(\Sigma)$.
Since $Q_{u,m}$ is onto, the fiber over $u$ meets $P^{-m}(U_{+})\subset\Om_{+}$.
Together with Proposition~\ref{prop:full}, this gives $\prw(\Om_{+})=\Bg$.
The assertions for $\Om_{-}$ follow by complex conjugation.
\end{proof}

\subsection{The common boundary over \texorpdfstring{$\Bg$}{B\_g}}
Fix $u\in\Bg$ and let $U\subset\C$ be a disk meeting the fiber Julia set $J_{u}$.
We shall show that $U\times\{u\}$ meets both $\Om_{+}$ and $\Om_{-}$.
By complete invariance, it suffices to show that the forward orbit of this disk meets both $U_{+}$ and $U_{-}$.

Write $X_{\pm}=\partial\Om_{\pm}$ and $\Om_{\pm,u}=\{z\in\C:(z,u)\in\Om_{\pm}\}$.
By elementary topology, the boundary of a slice is contained in the corresponding slice of the boundary,
that is, $\partial\Om_{\pm,u}\subset\{z\in\C:(z,u)\in X_{\pm}\}$.

For $u\in\Bg$, let
\[
  K_{u}=\{z\in\C:\sup_{n\geqslant 0}|Q_{u,n}(z)|<\infty\}.
\]
Then $J_{u}=\partial K_{u}$.
Indeed, by \eqref{eq:escape}, we have $|Q_{u,n}|<4$ on $K_{u}$,
and $Q_{u,n}\rightarrow\infty$ locally uniformly on $\C\setminus K_{u}$.
If the family $(Q_{u,n})_{n}$ were normal on a disk meeting $\partial K_{u}$,
a subsequential limit would be finite at a boundary point and identically infinite
on a nonempty open subset of the disk, a contradiction.
Since $Q_{u,k}$ is open and $K_{u}=Q_{u,k}^{-1}(K_{g^{k}(u)})$, it follows that
\begin{equation}\label{eq:pull-julia}
  Q_{u,k}^{-1}(J_{g^{k}(u)})=J_{u}.
\end{equation}

\Needspace{8\baselineskip}
\begin{proposition}\label{prop:common}
For every $u\in\Bg$, we have
\[
  J_{u}\subset\partial\Om_{+,u}\cap\partial\Om_{-,u}.
\]
In particular, $J_{u}\times\{u\}\subset X_{+}\cap X_{-}$.
Moreover,
\[
  X_{+}\cap(\C\times\Bg)=X_{-}\cap(\C\times\Bg).
\]
\end{proposition}

\begin{proof}
Let $D$ be either a horizontal disk $U\times\{u\}$ with $u\in\Bg$ and $U\cap J_{u}\ne\varnothing$,
or a bidisk $U\times V$, with $V\Subset\Bg$, meeting $X_{+}\cup X_{-}$.
We claim that in either case $D$ meets both $\Om_{+}$ and $\Om_{-}$.

The claim implies that every disk about $z\in J_{u}$ meets both $\Om_{+,u}$ and $\Om_{-,u}$.
Since these sets are disjoint and open, $z$ belongs to both boundaries.
In particular, $(z,u)\in X_{+}\cap X_{-}$.
Similarly, if $(z,u)\in X_{+}\cup X_{-}$ and $u\in\Bg$, every sufficiently small bidisk
about $(z,u)$ meets both components, so $(z,u)\in X_{+}\cap X_{-}$.

To prove the claim, first note that $D$ contains a point $p$ with bounded orbit
and a point $q$ whose orbit escapes under $P$.
For a horizontal disk this follows from $J_{u}=\partial K_{u}$.
A bidisk meeting $X_{+}$ or $X_{-}$ meets the corresponding Fatou component
and thus contains a point with bounded orbit.
If every orbit in the bidisk were bounded, \eqref{eq:escape} would give $\|P^{n}\|<4$
throughout the bidisk for all $n$.
The iterates would then form a normal family there, a contradiction.

Fix a sign.
For $u\in\prw(D)$ put $u_{n}=g^{n}(u)$ and $a_{n}(u)=\zeta^{\pm}(u_{n})$ for large $n$.
Since $\phi_{g}$ is bounded on $\overline{\prw(D)}\subset\Bg$, both $\phi_{g}(u)+n$
and $\overline{\phi_{g}(u)}+n$ lie in $\Sigma$ for all large $n$, uniformly in $u\in\prw(D)$.
By Section~\ref{sec:base}, $u_{n}=w(\phi_{g}(u)+n)$.
The map $w$ commutes with complex conjugation, so both $u_{n}$ and $\overline{u_{n}}$ belong to $w(\Sigma)$.
Moreover, \eqref{eq:inverse-base} gives $u_{n}\sim1/n$ uniformly.
Since $r>1/6$ on $\Sigma$ and the two points $\zeta^{\pm}(u_{n})$ are separated
by $\pi|\sqrt{u_{n}}|$, there is a constant $c_{0}>0$ such that
\[
  \D(a_{n}(u),c_{0}/\sqrt{n})\times\{u_{n}\}\subset U_{\pm}
\]
uniformly in $u$.

Suppose that no orbit from $D$ enters $U_{\pm}$.
Let $L$ be the complex line through $p$ and $q$.
For all large $n$, the function
\[
  h_{n}(z,u)=\log\big(n|Q_{u,n}(z)-a_{n}(u)|\big)
\]
is positive and harmonic on $D\cap L$.
Indeed, $Q_{u,n}(z)-a_{n}(u)$ is holomorphic and has modulus at least $c_{0}/\sqrt{n}$ on $D$.
At $p$ the orbit is bounded. At $q$ the second coordinate tends to zero, so
\eqref{eq:escape} gives $|\prz(P^{n}(q))|\geqslant c\,8^{n}$ for some $c>0$ and all large $n$.
Harnack's inequality on the convex domain $D\cap L$ now gives
\[
  n\log 8-O(1)\leqslant h_{n}(q)\leqslant C h_{n}(p)=O(\log n),
\]
where $C$ is independent of $n$.
This is impossible. Thus some orbit from $D$ enters $U_{\pm}$.
By complete invariance, $D$ meets $\Om_{\pm}$, as claimed.
\end{proof}

\begin{remark}
For $u\in\Bg$, every disk in the fiber $\C\times\{u\}$ meeting $J_{u}\times\{u\}$
contains points of $\Om_{+}$, points of $\Om_{-}$ and escaping points.
In this respect $J_{u}$ plays the same role as the unit circle in Figure~\ref{fig:spirals}.
Indeed, we have
\[
  \begin{aligned}
    \partial\D
    &=\partial U^{+}\cap\partial U^{-}\cap
    \partial(\C\setminus\overline{\D}),\\
    J_{u}
    &=\partial\Om_{+,u}\cap\partial\Om_{-,u}\cap
    \partial(\C\setminus K_{u}).
  \end{aligned}
\]
The distinction between the boundary of a slice and the slice of a boundary is particularly clear at $u=0$.
Both $\Om_{+,0}$ and $\Om_{-,0}$ are empty, yet $K(f)\times\{0\}\subset X_{+}\cap X_{-}$
by the \hyperlink{accessibility}{remark} following Proposition~\ref{prop:tilted-fiber}
and the identity $\overline{\Bf}=K(f)$.
\end{remark}

\subsection{The common boundary over \texorpdfstring{$J(g)$}{J(g)}}
It remains to show that $X_{+}$ and $X_{-}$ coincide over $J(g)$.
We first consider the fibers over the backward orbit of zero.
To treat the remaining fibers, we use the density of this orbit in $J(g)$ and the fact
that $\Bg$ is a Jordan domain.

Let $Y$ be the closure of $X_{+}\cap(\C\times\Bg)$.
By Proposition~\ref{prop:common}, this is also the closure of $X_{-}\cap(\C\times\Bg)$.
The components $\Om_{\pm}$ and the basin $\Bg$ are completely invariant under $P$ and $g$, respectively.
Since $P$ is open and continuous, $X_{\pm}\cap(\C\times\Bg)$ and its closure $Y$
are completely invariant under $P$.

\begin{lemma}\label{lem:dense}
We have
\[
  K(f)\times\{0\}\subset Y=X_{+}=X_{-}.
\]
\end{lemma}

\begin{proof}
We first show that $K(f)\times\{0\}\subset Y$.
Fix $z\in\Bf$.
By the \hyperlink{accessibility}{remark} following Proposition~\ref{prop:tilted-fiber},
for all sufficiently large $T$, the path
\[
  t\longmapsto\big(z,w(T(1+it))\big),\quad -1\leqslant t\leqslant 1,
\]
joins $\Om_{+}$ to $\Om_{-}$ in $\C\times\Bg$.
This path must meet their common boundary over $\Bg$.
By \eqref{eq:inverse-base}, we have
\[
  Tw\big(T(1+it)\big)\longrightarrow \frac{1}{1+it}
\]
uniformly for $-1\leqslant t\leqslant 1$ as $T\rightarrow+\infty$ (Figure~\ref{fig:segment-boundary}).
Thus the paths shrink to $(z,0)$, so $(z,0)\in Y$.
The claim follows from $\overline{\Bf}=K(f)$.

Now suppose that $(z,\xi)\in X_{+}$ and $g^{k}(\xi)=0$.
Since the orbit of $(z,\xi)$ stays in the bounded set $X_{+}$,
we have $P^{k}(z,\xi)\in K(f)\times\{0\}\subset Y$.
By backward invariance of $Y$, we get $(z,\xi)\in Y$.

\InsertFigure{segment-boundary}

Finally let $(z,\xi)\in X_{+}$ with $\xi\in J(g)$, and choose $(z_{j},u_{j})\in\Om_{+}$ tending to $(z,\xi)$.
The backward orbit of zero is dense in $J(g)$, so we can take $\xi_{j}\rightarrow\xi$
with $g^{k_{j}}(\xi_{j})=0$.
Join $u_{j}$ to $\xi_{j}$ by an arc in $\overline{\Bg}$ whose interior lies in $\Bg$
and whose diameter tends to zero.
Indeed, a Riemann map onto the Jordan domain $\Bg$ extends homeomorphically to the closed disk
by Carath\'eodory's theorem.
We take the image of the straight segment joining the two preimages.

Since $(z_{j},u_{j})\in\Om_{+}$ and $(z_{j},\xi_{j})\notin\Om_{+}$,
there is a point $v_{j}$ on the arc such that $(z_{j},v_{j})\in X_{+}$.
If $v_{j}\ne\xi_{j}$, then $v_{j}\in\Bg$, so $(z_{j},v_{j})\in Y$.
If $v_{j}=\xi_{j}$, the preceding argument gives the same conclusion.
Since the diameters of the arcs tend to zero, $(z_{j},v_{j})\rightarrow(z,\xi)$.
Thus $(z,\xi)\in Y$.
This proves $X_{+}=Y$.
Complex conjugation gives $X_{-}=Y$.
\end{proof}

\begin{proof}[Proof of Proposition~\ref{prop:components}]
The domains $U_{+}$ and $U_{-}$ in Proposition~\ref{prop:domains} are complex conjugates of each other.
Since $P$ commutes with complex conjugation, the Fatou components $\Om_{+}$
and $\Om_{-}$ containing them are also complex conjugates of each other.
Proposition~\ref{prop:full} gives the stated bound and convergence,
and Proposition~\ref{prop:limits} shows that the components are distinct.
By Proposition~\ref{prop:invariance}, both components are completely invariant.
By Lemma~\ref{lem:dense}, they have a common boundary $X$ containing $K(f)\times\{0\}$.
Finally, Proposition~\ref{prop:common} gives $J_{w}\times\{w\}\subset X$ for every $w\in\Bg$.
\end{proof}

\Needspace{14\baselineskip}

\section{Parabolic implosion}\label{sec:transit}

In Section~\ref{sec:construction} we used estimates on $|q_{w}|$ to construct two invariant families of disks.
We now estimate the change in the argument of $q_{w_{j}}(z_{j})$ along an orbit of $P$.

Consider an orbit with $z$ in a compact subset of $\Bf$ and $w$ small and close to the positive real axis.
Roughly speaking, the first coordinate initially follows the orbit of $z$ under $f$ towards zero.
When $|z_{j}|^{2}\asymp|w_{j}|$, the perturbation $\pi^{2} w_{j}/4$ is of the same
order as the displacement $f(z_{j})-z_{j}$.
For the orbits considered below, the first coordinate then leaves this region along
the repelling petal and once again follows the dynamics of $f$.
We call this a \emph{passage}.
In the real model of Section~\ref{sec:passage-time}, the $q$-coordinate makes one
full turn around the unit circle during a passage.

\subsection{Fatou coordinates and the Lavaurs map}\label{sec:fatou-coordinates}

Put $U=-1/z$. For $R_{0}$ sufficiently large, let $P^{\mathrm{att}}$ and $P^{\mathrm{rep}}$ be the
petals corresponding to the half-planes $\Rp U>R_{0}$ and $\Rp U<-R_{0}$, respectively.
Since $f(z)=-g(-z)$, we take $\phi(z)=\phi_{g}(-z)$ as the attracting Fatou coordinate
of $f$ on $\Bf$.
On $P^{\mathrm{rep}}$ we normalize the repelling Fatou coordinate $\phi^{\mathrm{rep}}$
so that its expansion in $U$ also has zero constant term.
The expansions in \cite[proof of Proposition~2.1.3]{Zin} give
\begin{equation}\label{eq:fatou-norm}
  \begin{aligned}
    \phi(-1/U)&=U+O(1/\Rp U) &&(\Rp U\rightarrow+\infty),\\
    \phi^{\mathrm{rep}}(-1/U)&=U+O(1/|\Rp U|) &&(\Rp U\rightarrow-\infty).
  \end{aligned}
\end{equation}
Let $\phi_{\mathrm{att}}^{-1}$ denote the inverse of $\phi|_{P^{\mathrm{att}}}$ on a right half-plane.
We extend $(\phi^{\mathrm{rep}})^{-1}$ from a left half-plane to a map $\psi:\C\rightarrow\C$ by setting
\[
  \psi(W)=f^{\ell}\big((\phi^{\mathrm{rep}})^{-1}(W-\ell)\big)
    \quad(\ell\text{ a sufficiently large integer}).
\]
By the functional equation for $\phi^{\mathrm{rep}}$, this definition is independent of the choice of $\ell$.
Thus $\psi$ is entire and $\psi(W+1)=f(\psi(W))$.
Since $f$ has no finite exceptional point, $\psi$ is surjective by Picard's theorem.
Both $\phi$ and $\psi$ commute with complex conjugation.

For $s\in\C$, let $T_{s}(Z)=Z+s$.
Translating the attracting Fatou coordinate by $s$ and then applying the repelling
parametrization $\psi$, we obtain the \emph{Lavaurs map of phase $s$}
\[
  \Bf\xrightarrow{\ \phi\ }\C
    \xrightarrow{\ T_{s}\ }\C
    \xrightarrow{\ \psi\ }\C,\quad
  L_{s}(z)=\psi(\phi(z)+s).
\]
Thus $L_{s+1}=f\circ L_{s}$.
If $L_{s}(z)\in A_{\infty}=\C\setminus K(f)$, then $f^{n}(L_{s}(z))\rightarrow\infty$.
If $L_{s}(z)\in\Bf$, we may apply another Lavaurs map at $L_{s}(z)$.
In Section~\ref{sec:separate} we shall choose the phase so that the first coordinate
is close to the repelling fixed point $-1$ of $f$ at the end of the first passage.
We can then vary the time spent near $-1$ before the second passage.

\subsection{The passage time and the Lavaurs phase}\label{sec:passage-time}
We return to the equation $\dot z=z^{2}+a^{2}$ of Section~\ref{sec:disks}.
For $a=0$, a real solution starting at a negative point approaches zero but never reaches it.
For $a>0$, the velocity is at least $a^{2}$ on the real axis, so the solution crosses zero in finite time.
To estimate the passage time, we first keep $w=1/\tau$ fixed, with $\tau>0$ and $a=\pi/(2\sqrt{\tau})$.

Integrating the reciprocal of the velocity as in \cite[\S2.6.1]{Sh}, we find that the time
needed to go from $-\infty$ to $+\infty$ is
\[
  \int_{-\infty}^{+\infty}\frac{dx}{x^{2}+a^{2}}
    =\frac{\pi}{a}=2\sqrt{\tau}.
\]

The time integral also explains the choice of circles in Section~\ref{sec:disks}.
Indeed, for $M_{a}(z)=(z-ia)/(z+ia)$ we have
\[
  \frac{1}{z^{2}+a^{2}}
  =\frac{1}{2ia}\left(\frac{1}{z-ia}-\frac{1}{z+ia}\right)
  =\frac{1}{2ia}\frac{M_{a}'(z)}{M_{a}(z)}.
\]
Thus $M_{a}'(z)\dot z=2iaM_{a}(z)$ along each nonconstant solution.
The modulus of $M_{a}(z)$ is constant and its argument increases at the rate $2a=\pi\sqrt{w}$.
In time $\pi/a$, the argument increases by $2\pi$.
Thus the real passage corresponds to one full turn around the unit circle,
starting at $1$ as $x\rightarrow-\infty$ (Figure~\ref{fig:real-bottleneck}).
At a fraction $t$ of the passage time, $0<t<1$, we have $M_{a}(x)=e^{2\pi it}$ and hence $x=-a\cot(\pi t)$.

\InsertFigure{real-bottleneck}

Returning to the skew product, we have $q_{w}(z)=M_{a}(z-c_{2}w)$ by \eqref{eq:q}
for $w>0$ and $a=\pi\sqrt{w}/2$.
To count turns as $w$ varies, we write $q_{w}(z)=e^{2\pi iZ}$.
By \eqref{eq:inverse} we obtain the universal covering
$\psi_{w}:\C\rightarrow\sph\setminus\{\zeta^{+}(w),\zeta^{-}(w)\}$ introduced in \cite[(7), p.~275]{ABDPR},
\[
  z=\psi_{w}(Z)
    =c_{2}w+c_{1}\sqrt{w}\,\frac{1+e^{2\pi iZ}}{1-e^{2\pi iZ}}
    =c_{2}w-\frac{\pi}{2}\sqrt{w}\cot(\pi Z).
\]
The lift $Z$ is defined modulo $\mathbb{Z}$, with $\Ip Z=-(2\pi)^{-1}\log|q_{w}(z)|$.
Since the coefficient of $z^{3}$ in $f$ is one, the logarithmic correction in
\cite[(8) and Definition~2.3]{ABDPR} vanishes.

We now let the base point move. For real $\tau\gg1$, put $w_{j}=w(\tau+j)$.
The leading term in \eqref{eq:lift} gives the same rotation through $\pi\sqrt{w_{j}}$
as the differential equation with $w=w_{j}$ fixed for one unit of time.
In the $Z$-coordinate this is a translation by $\sqrt{w_{j}}/2$, which is approximately
$1/(2\sqrt{\tau+j})$ by \eqref{eq:inverse-base}.
Thus we can estimate the number of turns in $T$ iterates by the integral
\[
  I_{\tau}(T)=\int_{0}^{T}\frac{dt}{2\sqrt{\tau+t}}
    =\sqrt{\tau+T}-\sqrt{\tau}.
\]
Since $w_{j}$ decreases, the rotation slows down.
Solving $I_{\tau}(T)=1$ gives $T=2\sqrt{\tau}+1$, one more unit of time than in the model with $w$ fixed.

For $N=2\sqrt{\tau}+O(1)$, one more step accounts for about $1/N$ of a turn in this model.
It increases the limiting Lavaurs phase by one.
Indeed, suppose that $F_{\tau}^{N}(z)\rightarrow L_{s}(z)$ as $\tau\rightarrow+\infty$.
Since $w(\tau+N)\rightarrow0$, we have
$F_{\tau}^{N+1}(z)=f_{w(\tau+N)}(F_{\tau}^{N}(z))\rightarrow f(L_{s}(z))=L_{s+1}(z)$.
This suggests measuring the phase by the difference between $N$ and the predicted passage time.
We therefore set
\[
  N-(2\sqrt{\tau}+1)=s,\quad
  \tau=\tfrac{1}{4}(N-1-s)^{2}.
\]
A bounded change in $\tau$ changes the predicted phase by $O(1/N)$.
We now justify this choice for complex $s$ as well.

\Needspace{12\baselineskip}
\begin{proposition}\label{prop:transit}
Let $N$ tend to infinity through the positive integers and set $\tau=\tfrac{1}{4}(N-1-s)^{2}+d$.
Then, uniformly for $s,d$ in bounded subsets of $\C$ and $z$ in a compact subset of $\Bf$, we have
\[
  F_{\tau}^{N}(z)=L_{s}(z)+o(1).
\]
In particular, taking $N=2m+1$ and replacing $d$ by $d-s^{2}/4$, we obtain
\[
  F_{m^{2}-ms+d}^{2m+1}(z)=L_{s}(z)+o(1)\quad(m\rightarrow\infty)
\]
with the same uniformity.
\end{proposition}

\looseness=-1
The case $s=0$, $\tau=m^{2}$ and $N=2m+1$ was proved in \cite[Proposition~A]{ABDPR}.
See also \cite[Theorem~1.1]{AB} for non-autonomous parabolic implosion.
We give a proof here since the estimates for orbits starting partway through a
passage will be needed near the endpoints of an arc in Section~\ref{sec:curve}.

\begin{remark}
A change of $o(m)$ in the initial Fatou coordinate of $g$ leaves the limiting phase unchanged,
whereas one additional iterate increases it by one.
More precisely, if $\tau_{m}=m^{2}-ms+o(m)$, then for every fixed $k\in\mathbb{Z}$,
\[
  F_{\tau_{m}}^{2m+1+k}(z)\longrightarrow L_{s+k}(z)
\]
locally uniformly on $\Bf$.
Indeed, put $\widetilde{s}_{m}=(m^{2}-\tau_{m})/m$.
Since $\widetilde{s}_{m}\rightarrow s$, the assertion follows from Proposition~\ref{prop:transit}
with $N=2m+1+k$, phase $\widetilde{s}_{m}+k$ and $d=-\widetilde{s}_{m}^{2}/4$.
\end{remark}

\Needspace{10\baselineskip}
\looseness=-1
By varying the initial value of the second coordinate, we can make the first
coordinate land at any prescribed point in $\C$.
Indeed, fix $z\in\Bf$ and $y\in\C$.
Since $\psi$ is surjective, we may choose $s_{0}$ such that $L_{s_{0}}(z)=y$.
By Proposition~\ref{prop:transit} and Rouch\'e's theorem applied on a sufficiently small
circle about $s_{0}$, for all sufficiently large $m$ there exists $s_{m}$ inside the circle such that
\[
  F_{m^{2}-ms_{m}}^{2m+1}(z)=y,\qquad s_{m}\longrightarrow s_{0}.
\]
If $s_{0}$ is a simple zero of $s\mapsto L_{s}(z)-y$, then $s_{m}$ is unique inside the circle.
Figure~\ref{fig:exit-experiment} illustrates this for $z=-1/2$ and $y=-1$.

\InsertFigure{exit-experiment}

\subsection{The lifted orbit}
Let $w_{j}=w(\tau+j)$, $z_{j}=F_{\tau}^{j}(z_{0})$ and $q_{j}=q_{w_{j}}(z_{j})$,
with $\tau$ as in Proposition~\ref{prop:transit}.
We rescale the coordinate $Z$ introduced in Section~\ref{sec:passage-time}
so that one turn corresponds to a translation by $N$, setting
\begin{equation}\label{eq:rescaled-lift}
  \widehat{Z}_{j}=NZ_{j}=\frac{N}{2\pi i}\log q_{j}.
\end{equation}
Thus $\widehat{Z}_{j}$ is defined modulo $N$, and
$z_{j}=c_{2}w_{j}-a_{j}\cot(\pi\widehat{Z}_{j}/N)$, where $a_{j}=\frac{\pi}{2}\sqrt{w_{j}}$.
Given $\widehat{Z}_{0}$, we choose successive lifts by taking
$\widehat{Z}_{j+1}-\widehat{Z}_{j}=\frac{N}{2\pi i}\log(q_{j+1}/q_{j})$,
using the branch of the logarithm near $1$ with $\log 1=0$.

In Section~\ref{sec:passage-time} we estimated the number of turns in $j$ iterates
by $I_{\tau}(j)=\sqrt{\tau+j}-\sqrt{\tau}$.
We now compare this estimate with the actual orbit, allowing the orbit to start
partway through a passage.

\Needspace{10\baselineskip}
\begin{lemma}\label{lem:steps}
Fix bounds for $|s|$ and $|\Ip \widehat{Z}_{0}|$.
Let $R$ be sufficiently large and suppose that $R\leqslant\Rp \widehat{Z}_{0}<N-R$.
For all sufficiently large $N$, there is a least integer $J<2N$ such that $\Rp \widehat{Z}_{J}\geqslant N-R$.
Moreover, we have
\begin{gather}
  \widehat{Z}_{j} = \widehat{Z}_{0}+j+\frac{j}{N}\left(1+s-\frac{j}{N}\right)
    +O(1/R)+o_{N}(1) \quad(0\leqslant j\leqslant J),\label{eq:turn}\\
  \phi^{\mathrm{rep}}(z_{J})=\widehat{Z}_{J}-N+O(1/R)+o_{N}(1),\quad
  R-2\leqslant N-\Rp \widehat{Z}_{J}\leqslant R . \label{eq:turn-exit}
\end{gather}
The constants in the $O(1/R)$ terms are independent of $d$.
For fixed $R$, the $o_{N}(1)$ terms are uniform for $d$ in any bounded subset of $\C$.
\end{lemma}

\begin{proof}
Put $m_{j}=\min(\Rp\widehat{Z}_{j},N-\Rp\widehat{Z}_{j})$.
As long as $m_{j}\geqslant R$, $|\Ip\widehat{Z}_{j}|\leqslant N/10$ and $j<2N$,
it follows from \eqref{eq:rescaled-lift} that $1/2<|q_{j}|<2$ and
$|1-q_{j}|\geqslant 2|q_{j}|^{1/2}\sin(\pi\Rp\widehat{Z}_{j}/N)\gtrsim m_{j}/N$.
Since $|\sqrt{w_{j}}|\asymp 1/N$, Lemma~\ref{lem:mobius} applies for $R$ sufficiently
large and gives $q_{j+1}/q_{j}=e^{\pi i\sqrt{w_{j}}}+O(1/(Nm_{j}^{2}))$.
In particular, the next lift is well defined.
Taking logarithms and comparing with the increment of $NI_{\tau}$, we obtain
\[
  \begin{aligned}
    \widehat{Z}_{j+1}-\widehat{Z}_{j}
      &=\tfrac{N}{2}\sqrt{w_{j}}+O(m_{j}^{-2}),\\
    N\big(I_{\tau}(j+1)-I_{\tau}(j)\big)
      &=\tfrac{N}{2}\sqrt{w_{j}}+O(N^{-2}),
  \end{aligned}
\]
where the second estimate follows from \eqref{eq:inverse-base} and the integral formula
for $I_{\tau}$ in Section~\ref{sec:passage-time}.

Since $\tfrac{N}{2}\sqrt{w_{j}}=1+O(1/N)$, the real part of each increment of
$\widehat{Z}_{j}$ lies between $1/2$ and $2$.
Thus each unit interval contains at most three of the real parts $\Rp\widehat{Z}_{k}$.
Summing from both ends of $[R,N-R]$, we obtain $\sum_{k<j}m_{k}^{-2}=O(1/R)$.
Hence, up to and including the first index at which one of the above conditions fails,
\[
  \widehat{Z}_{j}=\widehat{Z}_{0}+NI_{\tau}(j)+O(1/R)+O(1/N).
\]
Squaring $\sqrt{\tau+j}=\sqrt{\tau}+I_{\tau}(j)$ gives
$NI_{\tau}(j)-j=I_{\tau}(j)(N-2\sqrt{\tau}-I_{\tau}(j))$.
Since $I_{\tau}(j)=j/N+O(1/N)$ for $j\leqslant 2N$ and
$N-2\sqrt{\tau}=1+s+O_{d}(1/N)$, this proves \eqref{eq:turn}.

In particular, $|\Ip\widehat{Z}_{j}|$ remains bounded.
The bounds on the real increments thus imply that $J<2N$ and
$R-2\leqslant N-\Rp\widehat{Z}_{J}\leqslant R$.
For fixed $R$, the quantity $\widehat{Z}_{J}-N$ is bounded.
Since $Na_{J}/\pi\rightarrow 1$, expanding the cotangent near $\pi$ gives
$-1/z_{J}=\widehat{Z}_{J}-N+o_{N}(1)$.
The estimate for $\phi^{\mathrm{rep}}(z_{J})$ now follows from \eqref{eq:fatou-norm}.
\end{proof}

The imaginary part of the correction term in \eqref{eq:turn} is $(j/N)\Ip s$.
At the end of a full passage, $j/N\to1$ and the correction term is $s+o(1)$.

\begin{proof}[Proof of Proposition~\ref{prop:transit}]
Let $R$ be sufficiently large with $p=2R$ an integer.
As $N\rightarrow\infty$, $F_{\tau}^{p}$ converges to $f^{p}$ uniformly on the given compact subset of $\Bf$.
After $p$ iterates we reindex the orbit and start the lift at $z_{0}=F_{\tau}^{p}(z)$.
The base Fatou coordinate is now $\tau+p$, so $d$ becomes $d+p$.
Taking the logarithm near $1$ with $\log 1=0$ in \eqref{eq:rescaled-lift}, we obtain
\[
  \widehat{Z}_{0}=-\frac{1}{F_{\tau}^{p}(z)}+o_{N}(1)
    =p+\phi(z)+O(1/R)+o_{N}(1).
\]
Indeed, by \eqref{eq:q}, $\log q_{w}(z)=-2c_{1}\sqrt{w}/z+O(w)$ away from zero,
and the second equality follows from \eqref{eq:fatou-norm} and $\phi(f^{p}(z))=\phi(z)+p$.

Lemma~\ref{lem:steps} now applies and gives $J=N+O_{R}(1)$.
Hence the correction term in \eqref{eq:turn} at $j=J$ is $s+o_{N}(1)$.
The number of remaining iterates is $\ell=N-p-J=R+O(1)>0$.
By \eqref{eq:turn-exit}, we obtain
\[
  \phi^{\mathrm{rep}}(z_{J})+\ell=\phi(z)+s+O(1/R)+o_{N}(1).
\]
For fixed $R$, the number $\ell$ is bounded independently of $N$.
We may therefore replace each of the last $\ell$ fiber maps by $f$ with an error of $o_{N}(1)$.
Using the functional equation for $\psi$, we obtain
$F_{\tau}^{N}(z)=\psi(\phi^{\mathrm{rep}}(z_{J})+\ell)+o_{N}(1)$.
Since the argument of $\psi$ remains in a fixed compact set, the first assertion follows
by letting $N$ and then $R$ tend to infinity.

For the last assertion, take $N=2m+1$.
Since $(N-1-s)^{2}/4=m^{2}-ms+s^{2}/4$, it suffices to replace $d$ by $d-s^{2}/4$, which remains bounded.
\end{proof}

\section{An escaping curve}\label{sec:curve}

In this section we construct a Jordan curve $\Gamma$ surrounding $i$ in the $z$-plane.
We show that for all sufficiently large $m$ and all $s$ in a fixed compact subset
of a horizontal strip, every point $(z,w(m^{2}-ms))$ with $z\in\Gamma$ escapes under
$P$ (Proposition~\ref{prop:escape}).
In Section~\ref{sec:separate} we will use this curve at the beginning of the second passage,
together with the fact that $f$ maps $i$ to its repelling fixed point $-1$.

Recall that $L_{s}=\psi\circ T_{s}\circ\phi$, where $T_{s}(Z)=Z+s$.
We construct an arc $A$ with endpoints on $\partial\Bf$ and interior in $\Bf$.
The map $\phi$ sends the open arc onto a horizontal ray.
We can then choose $s$ so that $\psi$ maps the translated ray into the basin of infinity of $f$.
Let $b$ be the critical point of $f$ in the upper half-plane.
The two lifts of $\phi(b)+[0,\infty)$ under $\phi$ starting at $b$, together
with their endpoints, form the inner arc $A$ of $\Gamma$.
We join its endpoints by an outer arc whose interior lies in the basin of infinity.
The two endpoints require a separate argument, since $L_{s}$ is not defined there.

\subsection{The escape strip}
Put
\[
  b=\frac{-1+i\sqrt{2}}{3},\quad H=\Ip\phi(b),\quad
  A_{\infty}=\C\setminus K(f),\quad \mathcal{E}=\psi^{-1}(A_{\infty}).
\]
For $z\in\Bf$, we have $L_{s}(z)\in A_{\infty}$ if and only if $\phi(z)+s\in\mathcal{E}$.
For $s_{2}=-iH/2$, the translation $T_{s_{2}}$ takes the lines of heights $0$ and $H$
to those of heights $-H/2$ and $H/2$, respectively.
By the following lemma, both translated lines lie in the interior of a horizontal
strip contained in $\mathcal{E}$ (Figure~\ref{fig:shift}).

\begin{lemma}\label{lem:heights}
With the normalizations of Section~\ref{sec:transit}, we have
\[
  0<\frac{H}{2}<\frac{6}{5},\quad
  \{Z:|\Ip Z|\leqslant 6/5\}\subset\mathcal{E}.
\]
\end{lemma}

\InsertFigure{shift}

\begin{proof}
We first show that the closed strip lies in $\mathcal{E}$.
Since $J(f)=\partial\Bf$ is a Jordan curve, the B\"ottcher coordinate
$\mathfrak{b}:A_{\infty}\rightarrow\{|\xi|>1\}$, normalized to be tangent to the
identity at infinity, extends homeomorphically to the boundary.
It is positive on the positive real axis, satisfies $\mathfrak{b}(f(z))=\mathfrak{b}(z)^{3}$
and maps $0$ to $1$.
Set $m_{0}=\pi/(2\log 3)$.
For $|\Ip v|<m_{0}$, the real part of $3^{v}$ is positive.
Thus $\xi=\exp(3^{v})$ satisfies $|\xi|>1$, and translation by one in the $v$-plane
corresponds to cubing in the $\xi$-plane.

We construct a univalent map $p$ from the strip $|\Ip v|<m_{0}$ into $\mathcal{E}$
which commutes with translation by one and with complex conjugation.
For each $v$ in the strip and all sufficiently large integers $\ell$, let
\[
  \xi_{\ell}(v)=\mathfrak{b}^{-1}\big(\exp(3^{v-\ell})\big),\quad
  p(v)=\phi^{\mathrm{rep}}(\xi_{\ell}(v))+\ell.
\]
Since $\xi_{\ell}\rightarrow 0$ locally uniformly and $f(\xi_{\ell+1})=\xi_{\ell}$,
we have $\Rp(-1/\xi_{\ell+1})=\Rp(-1/\xi_{\ell})-1+o(1)$.
Thus, on each compact subset of the strip, $\xi_{\ell}(v)$ belongs to the repelling petal
for all sufficiently large $\ell$.
The functional equation for $\phi^{\mathrm{rep}}$ shows that $p(v)$ is independent
of the choice of such an $\ell$.
If $p(v_{1})=p(v_{2})$, then $\xi_{\ell}(v_{1})=\xi_{\ell}(v_{2})$ for all large $\ell$.
Applying $\mathfrak{b}$ gives $\exp(3^{v_{1}-\ell})=\exp(3^{v_{2}-\ell})$.
For large $\ell$, both exponents are close to zero, so $3^{v_{1}-\ell}=3^{v_{2}-\ell}$.
Since $v\mapsto 3^{v}$ is injective on the strip, we get $v_{1}=v_{2}$.
By the definition of $p$, we have $p(v+1)=p(v)+1$ and $p(\overline{v})=\overline{p(v)}$.
In particular, $p$ maps $\R$ onto itself and is strictly increasing there.
Moreover, $\psi(p(v))=f^{\ell}(\xi_{\ell}(v)) =\mathfrak{b}^{-1}(\exp(3^{v}))$.

To find a horizontal strip in the image of $p$, put $S^{+}=\{0<\Ip v<m_{0}\}$ and $\Pi(Z)=e^{-2\pi iZ}$.
By symmetry and injectivity, $p(S^{+})$ is disjoint from $\R$.
Since $p$ is increasing on $\R$, $p(S^{+})$ lies in the upper half-plane.
By the univalence of $p$ and the relation $p(v+1)=p(v)+1$,
the map $\Pi(v)\mapsto\Pi(p(v))$ is a conformal isomorphism from $1<|\xi|<e^{2\pi m_{0}}$
onto $\mathcal{A}=\Pi(p(S^{+}))$.
It extends across the unit circle and maps it onto itself.
Thus $\operatorname{mod}\mathcal{A}=m_{0}$, and the inner complementary component
of $\mathcal{A}$ is $\overline{\D(0,1)}$.

If $|\xi|>1$ and $\xi\notin\mathcal{A}$, then $\xi$ lies in the outer complementary component.
The Gr\"otzsch extremal theorem and Ahlfors' estimate \cite[Ch.~III, \S\S A--B]{Ahl} give
\[
  m_{0}=\operatorname{mod}\mathcal{A}
    \leqslant \frac{1}{2\pi}\log(4|\xi|).
\]
It follows that $\mathcal{A}$ contains the round annulus $1<|\xi|<e^{2\pi m_{0}}/4$.
Since $p(S^{+})$ is invariant under integer translations, it contains the full
preimage of this annulus under $\Pi$.
By symmetry and the fact that $p(\R)=\R$, we obtain
\[
  \left\{Z:|\Ip Z|<m_{0}-\frac{\log 4}{2\pi}\right\}
  \subset\mathcal{E},\quad
  m_{0}-\frac{\log 4}{2\pi}>\frac{6}{5}.
\]
The last inequality follows from $\pi>3.14$, $\log3<1.10$ and $\log4<1.39$.

It remains to estimate $H$.
We follow the orbit of $f(b)$ in the coordinate $X=-1/z$.
In this coordinate $f$ takes the form $G(X)=-1/f(-1/X)=X+1-1/(X^{2}-X+1)$.
Put
\[
  X_{0}=-\frac{1}{f(b)}=\frac{7+4i\sqrt{2}}{3},\quad X_{j+1}=G(X_{j}).
\]
Write $X=X_{j}=x+iy$, $D=X^{2}-X+1$ and $X'=X_{j+1}=X+1-1/D$.
For $x\geqslant 7/3$ and $y>0$ we have $|D|\geqslant(x-1/2)^{2}>3$ and $\Ip D=(2x-1)y>0$.
Hence $\Rp X'>x+2/3$ and $\Ip X'>y$.
Starting at $X_{0}$, we therefore have $\Rp X_{j}\rightarrow+\infty$.
Since $\phi(-1/X_{j})=\phi(b)+j+1$, it follows from \eqref{eq:fatou-norm}
that $H=\lim_{j\rightarrow\infty}\Ip X_{j}$.

Put $h(Z)=\Ip(-1/Z)$.
To bound the increase in height $\Ip(X'-X)=h(D)$, we compare it with the decrease in $h(X-1)$.
Indeed,
\[
  \frac{1}{X-1}-\frac{1}{X'-1}=\frac{1}{D-1/X}.
\]
Since $|XD|\geqslant x(x-1/2)^{2}>7$ and $\Ip(D-1/X)>\Ip D$, we have
\[
  \frac{h(D)}{h(X-1)-h(X'-1)}
    =\frac{h(D)}{h(D-1/X)}
    \leqslant\left|1-\frac{1}{XD}\right|^{2}
    \leqslant (8/7)^{2}<4/3.
\]
Summing along the orbit gives
\[
  0<H\leqslant\Ip X_{0}+\frac{4}{3} h(X_{0}-1)
    =\frac{5\sqrt{2}}{3}<\frac{12}{5}.\qedhere
\]
\end{proof}

\subsection{A Jordan curve surrounding \texorpdfstring{$i$}{i}}
The functional equation gives $\phi'(b)=0$.
To lift the ray $\phi(b)+[0,\infty)$ at $b$, we first lift its translate by one at $f(b)$
and then pull back under $f$ (Figure~\ref{fig:critical}).

We enlarge the attracting petal until it contains $f(b)$.
For $c$ sufficiently large, let $U$ be the image of $\{\Rp W>c\}$ under the branch
$\phi_{\mathrm{att}}^{-1}$ of Section~\ref{sec:transit}.
Then $U$ is symmetric about the real axis and $f(U)\subset U$.
If $U$ contains no critical value of $f$, let $U'$ be the component of $f^{-1}(U)$ containing $U$.
Since $f$ is proper and $U$ is simply connected, $f$ maps $U'$ biholomorphically onto $U$.
Thus $U'\subset\Bf$ is again symmetric and forward invariant,
and $\phi=\phi\circ f-1$ maps $U'$ conformally onto $\{\Rp W>c-1\}$.

After finitely many such pullbacks the petal must contain a critical value.
Otherwise $\phi_{\mathrm{att}}^{-1}$ would extend to a nonconstant entire map into the bounded basin $\Bf$.
By symmetry the petal then contains both $f(b)$ and $\overline{f(b)}$.

Using the extended inverse, put
\begin{equation}\label{eq:ray}
  \eta(t)=\phi_{\mathrm{att}}^{-1}\big(\phi(b)+1+t\big),\quad t\geqslant 0.
\end{equation}
This is a simple arc starting at $f(b)$ in the upper half-plane.
It cannot meet the real axis since $\Ip\phi(\eta(t))=H>0$.
Since the petal is forward invariant and $\phi$ is univalent there, we have $f(\eta(t))=\eta(t+1)$.
For large $t$, $\eta(t)$ lies in the original petal.
By \eqref{eq:inverse-base} and $\phi(z)=\phi_{g}(-z)$ we have $X(t)=-1/\eta(t)=\phi(b)+1+t+o(1)$,
so $\eta(t)\rightarrow 0$ and $\Ip X(t)\rightarrow H$.

We now pull $\eta$ back under $f$ and take the component through $b$.
Since $b$ is a simple critical point, there are two local lifts $a_{1},a_{2}$ with $a_{1}(0)=a_{2}(0)=b$.
They extend disjointly over $t>0$, since $\eta(t)$ avoids both critical values there.
Neither can cross the real axis, as $f(\R)\subset\R$.

Since $0$ is a regular value of $f$, the tails of the two lifts are given by distinct inverse branches of $f$ near $0$.
As $\eta(t)\to 0$, the lifts therefore land at distinct preimages of $0$.
The only such points in the closed upper half-plane are $0$ and $e=(-1+i\sqrt{3})/2$.
Together with these endpoints, the two lifts form a simple arc $A$ through $b$.

\InsertFigure{critical}

Since $\Bf$ is completely invariant under $f$, both lifts lie in $\Bf$.
The functional equation gives $\phi(a_{j}(t))=\phi(\eta(t))-1=\phi(b)+t$ for $j=1,2$.
Thus $\phi$ maps both lifts onto the same horizontal ray of height $H$.
To move this ray into the escape strip of Lemma~\ref{lem:heights}, it suffices to choose a phase
$s\in\C$ satisfying $|H+\Ip s|<6/5$. For any such $s$, we have
\begin{equation}\label{eq:ray-escape}
  L_{s}(a_{j}(t))=\psi\big(\phi(b)+t+s\big)\in A_{\infty}.
\end{equation}

To close the curve, we use the external rays of $f$.
Let $\mathcal{R}(\theta)$ be the ray of angle $\theta$ in the B\"ottcher coordinate $\mathfrak{b}$.
The ray $\mathcal{R}(0)$ is the positive real axis.
As the external angles are tripled by $f$, the rays of angles $0,1/3,2/3$ land at the three preimages of $0$.
By symmetry and the normalization at infinity, $\mathcal{R}(1/3)$ is in the upper half-plane and lands at $e$.

Fix $r>1$.
Follow $\mathcal{R}(0)$ from $0$ to the equipotential $|\mathfrak{b}|=r$,
then follow this equipotential from angle $0$ to $1/3$, and return along $\mathcal{R}(1/3)$ to $e$.
This outer arc lies in $A_{\infty}$ except at its endpoints, where it meets $A$.
Together they form a Jordan curve $\Gamma$ with bounded complementary domain $V$ in the upper half-plane.

To locate $i$, consider the image of $\Gamma$ under $f$ (Figure~\ref{fig:outer}).
The map $f$ sends the two parts of $A$, from $e$ to $b$ and from $b$ to $0$,
onto the same arc $\eta$ with opposite orientations.
The two external ray segments also map onto the same segment of the positive real axis
with opposite orientations.
Since $-1$ lies on neither $\eta$ nor the positive real axis, the contributions of
each pair to the winding number about $-1$ cancel.
In the B\"ottcher coordinate, $f$ sends $r e^{2\pi i\theta}$ to $r^{3}e^{2\pi i(3\theta)}$.
As $\theta$ runs from $0$ to $1/3$, the image of the arc goes once counterclockwise around $|\mathfrak{b}|=r^{3}$.
Since $-1$ is a fixed point of $f$, it lies inside this equipotential.
Thus the winding number of $f(\Gamma)$ about $-1$ is one.
By the argument principle $V$ contains exactly one of the three preimages $-1,i,-i$ of $-1$.
We have proved
\[
  \overline{V}\subset\{\Ip z\geqslant 0\},\quad i\in V,\quad f(i)=-1.
\]

\InsertFigure{outer}

\subsection{Escape for the skew product}
On the open inner arc, \eqref{eq:ray-escape} leads us to choose $s$ so that $|H+\Ip s|<6/5$.
For points of $\Gamma$ near the endpoints $0$ and $e$ of $A$, we shall estimate how much
of a turn in the $q$-coordinate remains after one iterate.

We shall see that, up to a small error, the exit height is a convex combination
of $H+\Ip s$, $\Ip s$ and $0$. This leads us to consider the strip
\begin{equation}\label{eq:phase-strip}
  \mathcal{S}=\{s\in\C:|\Ip s|<6/5,\quad |H+\Ip s|<6/5\}.
\end{equation}
By Lemma~\ref{lem:heights}, this is the nonempty horizontal strip
$-6/5<\Ip s<6/5-H$, with $s_{2}=-iH/2$ on its midline (Figure~\ref{fig:shift}, right).
The freedom to vary $\Rp s$ will be useful when we choose the waiting time in Section~\ref{sec:separate}.

\begin{proposition}\label{prop:escape}
Let $\beta_{m}(s)=m^{2}-ms$.
For every compact set $K\subset\mathcal{S}$ and all sufficiently large integers $m$, every point of
\[
  \Gamma\times\{w(\beta_{m}(s))\},\quad s\in K,
\]
escapes under $P$.
\end{proposition}

\begin{proof}
Every compact subset of $A_{\infty}\times\{0\}$ has a neighborhood of escaping points.
Indeed, some fixed iterate of $P$ maps it outside the closed bidisk of radius four,
where \eqref{eq:escape} applies.

Suppose that along a sequence $m\rightarrow\infty$ there are $s=s(m)\in K$
and $\zeta_{m}\in\Gamma$ such that $(\zeta_{m},w(\beta_{m}(s)))$ does not escape.
Passing to a subsequence we may assume that $s\rightarrow s_{\infty} \in K$
and $\zeta_{m}\rightarrow\zeta\in\Gamma$.
The preceding observation excludes the open outer arc.
If $\zeta\in A\setminus\{0,e\}$, Proposition~\ref{prop:transit} and \eqref{eq:ray-escape} give
\[
  P^{2m+1}(\zeta_{m},w(\beta_{m}(s)))\longrightarrow
  (L_{s_{\infty}}(\zeta),0)\in A_{\infty}\times\{0\},
\]
again a contradiction.
It remains to consider the two endpoints.

Put $N=2m+1$ and $\beta=\beta_{m}(s)$.
Since $f(0)=f(e)=0$, we have $f(\zeta_{m})=x_{m}+iy_{m}\to0$.
We omit the subscript $m$ on $x$ and $y$ below. After one iterate we have
\[
  P(\zeta_{m},w(\beta))=(z_{0},w(\tau)),\quad
  z_{0}=x+iy+\frac{\pi^{2}}{4}w(\beta),\quad \tau=\beta+1.
\]
Write $w_{j}=w(\tau+j)$ and $z_{j}=F_{\tau}^{j}(z_{0})$.
Both parts of $A$ map under $f$ to $\eta$ (Figure~\ref{fig:outer}).
Thus on the open inner arc, $x+iy=\eta(t')$ with $t'\to\infty$.
Since $X(t')=-1/\eta(t')=\phi(b)+1+t'+o(1)$, we have $x<0$ and
$y/(x^{2}+y^{2})=\Ip X(t')\to H$.
Hence $y=O(x^{2})$ and $y=Hx^{2}+o(x^{2})$.
On the outer arc near either endpoint, $x\geqslant 0$ and $y=0$.
Thus $y=Hx_{-}^{2}+o(x^{2})$ on both arcs, where $x_{\pm}=\max\{\pm x,0\}$.

Although $z_{0}$ is close to $0$, we do not yet know how much of the passage remains.
To apply Lemma~\ref{lem:steps}, we first estimate $\widehat{Z}_{0}$.
Put $a=\pi/N$, so that $\pi^{2}w(\beta)/4=a^{2}+O(N^{-3})$ by \eqref{eq:inverse-base}.
Let $t=\tfrac12+\tfrac1\pi\arctan(x/a)$.
This is the fraction of the passage time spent in reaching $x$ in the real model of Section~\ref{sec:passage-time}.
Indeed, for $\dot{x}=x^{2}+a^{2}$ the total time is $\pi/a=N$ and
\[
  \int_{-\infty}^{x}\frac{d\xi}{\xi^{2}+a^{2}}=Nt,\qquad
  M_{a}(x)=e^{2\pi it},\qquad x=-a\cot(\pi t).
\]
The remaining time is $N(1-t)$.
At $x=-a,0,a$ in Figure~\ref{fig:three-entries}, it is $3N/4$, $N/2$ and $N/4$, respectively.

\InsertFigure{three-entries}

To compare $Nt$ with $\widehat{Z}_{0}$, consider the point in the fiber over $w_{0}$
corresponding to time $Nt$ in \eqref{eq:rescaled-lift},
\[
  \psi_{w_{0}}(t)=c_{2}w_{0}-a_{0}\cot(\pi t)
    =c_{2}w_{0}+\frac{a_{0}}{a}x,
    \qquad a_{0}=\tfrac{\pi}{2}\sqrt{w_{0}}.
\]
Since $\tau=(N-1-s)^{2}/4+1-s^{2}/4$, \eqref{eq:inverse-base} gives
$w_{0}=4/N^{2}+O(N^{-3})$ and $a_{0}/a=1+(1+s)/N+O(N^{-2})$.

Put $\rho=|x-ia|=(x^{2}+a^{2})^{1/2}$.
Since $y=O(x^{2})$, both $z_{0}$ and $\psi_{w_{0}}(t)$ are $x+O(\rho^{2})$,
whereas $\zeta^{\pm}(w_{0})=\pm ia+O(\rho^{2})$.
For large $m$ the disk $|\xi-x|<\rho/2$ contains both points and avoids $\zeta^{\pm}(w_{0})$.
On this disk we choose the branch $\widehat Z(\xi)=\frac{N}{2\pi i}\log q_{w_{0}}(\xi)$
for which $\widehat Z(\psi_{w_{0}}(t))=Nt$, and put $\widehat{Z}_{0}=\widehat Z(z_{0})$.

Along the segment joining $\psi_{w_{0}}(t)$ to $z_{0}$, we have
$\xi-\zeta^{\pm}(w_{0})=x\mp ia+O(\rho^{2})$.
Differentiating as in Section~\ref{sec:passage-time}, we obtain
\[
  \begin{aligned}
    \widehat Z'(\xi)
    &=\frac{a_{0}}{a}\frac{1}{(\xi-\zeta^{+}(w_{0}))(\xi-\zeta^{-}(w_{0}))}\\
    &=\frac{1+O(\rho)}{x^{2}+a^{2}+O(\rho^{3})}
     =\frac{1}{x^{2}+a^{2}}+O(1/\rho),
  \end{aligned}
\]
uniformly on the segment. Since its length is $O(\rho^{2})$, integration gives
\[
  \widehat{Z}_{0}-Nt=\frac{z_{0}-\psi_{w_{0}}(t)}{x^{2}+a^{2}}+O(\rho).
\]

Put $S=\Ip s$. Since $\Ip w(\beta)$ and $\Ip w_{0}$ are both $O(N^{-3})$, we have
\[
  \Ip(z_{0}-\psi_{w_{0}}(t))=y-x\Ip(a_{0}/a)+O(N^{-3})=y-xS/N+O(\rho^{3}).
\]
Thus $\Rp\widehat{Z}_{0}=Nt+O(1)$ and, using $x=-a\cot(\pi t)$ and $y=Hx_{-}^{2}+o(x^{2})$,
\[
  \Ip\widehat{Z}_{0}=\frac{y-xS/N}{x^{2}+a^{2}}+o(1)
    =H(\cos\pi t)_{+}^{2}+\frac{S}{2\pi}\sin(2\pi t)+o(1).
\]

\Needspace{6\baselineskip}
Since $N\sin(\pi t)=\pi/\rho\to\infty$, both $Nt$ and $N(1-t)$ tend to infinity,
even if $t$ tends to $0$ or $1$.
Lemma~\ref{lem:steps} now applies for fixed large $R$.
Let $J$ be the first index for which $\Rp\widehat{Z}_{J}\geqslant N-R$.
Taking real parts in \eqref{eq:turn} at $j=J$ and using $\Rp\widehat{Z}_{J}=N+O_{R}(1)$,
we obtain $Nt+J=N+O_{R}(1)$.
Thus $J/N=1-t+o(1)$.

At $j=J$ the correction term in \eqref{eq:turn} has imaginary part $SJ/N=S(1-t)+o(1)$.
Adding this to the initial height $\Ip\widehat{Z}_{0}$ and using \eqref{eq:turn-exit}, we obtain
\begin{equation}\label{eq:exit-height}
  \begin{aligned}
    \Ip\phi^{\mathrm{rep}}(z_{J})&=HP_{0}(t)+S W(t)+O(1/R)+o(1),\\
    P_{0}(t)&=(\cos\pi t)_{+}^{2},\quad
    W(t)=1-t+\frac{\sin(2\pi t)}{2\pi}.
  \end{aligned}
\end{equation}

To keep the exit height in the strip it suffices to show that $0\leqslant P_{0}(t)\leqslant W(t)\leqslant 1$.
Indeed, the leading term is then a convex combination of $H+S$, $S$ and $0$,
\[
  HP_{0}+SW=(H+S)P_{0}+S(W-P_{0})+0\cdot(1-W).
\]
To compare the weights, cut the unit disk by the chord joining $e^{i\pi t}$ to
$e^{-i\pi t}$ (Figure~\ref{fig:weights}).
The circular segment to the right of the chord has area $\pi t-\tfrac{1}{2}\sin(2\pi t)$.
Thus $W(t)$ is the fraction of the disk to its left.
For $t<1/2$ this part contains the concentric disk of radius $\cos(\pi t)$, whose area is $\pi P_{0}(t)$.
For $t\geqslant 1/2$ we have $P_{0}(t)=0$.
This proves the inequalities.

\InsertFigure{weights}

By Lemma~\ref{lem:heights}, the escape strip $|\Ip Z|\leqslant 6/5$ lies in $\mathcal{E}$.
The heights $H+S$, $S$ and $0$ stay a positive distance from its edges, uniformly for $s\in K$.
Choose $R$ large and then $m$ large so that the total error in \eqref{eq:exit-height}
is less than half this distance.
By \eqref{eq:turn-exit}, $\Rp\phi^{\mathrm{rep}}(z_{J})=-R+O(1)$.
Passing to a further subsequence of the integers $m$, we may therefore assume that
$\phi^{\mathrm{rep}}(z_{J})\to Z$ with $|\Ip Z|<6/5$.
Since $Z\in\mathcal{E}$ and $w_{J}\to0$, we obtain
\[
  P^{J+1}(\zeta_{m},w(\beta))=(z_{J},w_{J})
  \longrightarrow(\psi(Z),0)\in A_{\infty}\times\{0\},
\]
again a contradiction.
\end{proof}

\Needspace{8\baselineskip}
\section{Separation. Proof of Proposition B}\label{sec:separate}

Fix $z_{*}\in\Bf$.
For each $z$ near $z_{*}$, we seek a Jordan domain $\mathcal{T}_{n}(z)$ in the $w$-plane
such that $(z,w)$ escapes for every $w\in\partial\mathcal{T}_{n}(z)$, while $(z,w)\in X$
for some $w\in\mathcal{T}_{n}(z)$.
As illustrated in Figure~\ref{fig:proof}, we shall construct an inverse branch of
\[
  w\longmapsto y=Q_{w,N_{n}}(z)
\]
defined near $\overline{V}$ and depending holomorphically on $z$.
The images of $V$ and $\Gamma$ under this branch will be $\mathcal{T}_{n}(z)$ and its boundary, respectively.

At time $N_{n}$, we have $P^{N_{n}}(z,w)=(y,u)$, where $u=g^{N_{n}}(w)$.
We want the second passage to start at this time, with $\phi_{g}(u)=m^{2}-ms$
and $s$ in a fixed compact subset of $\mathcal{S}$.
For $y\in\Gamma$, Proposition~\ref{prop:escape} will then give escape of $(y,u)$ and hence of $(z,w)$.
Near $i\in V$, we shall use the fact that $f(i)=-1$ to find a point in the common boundary $X$.

As we observed after Proposition~\ref{prop:transit}, by varying $w$ we can make the first
coordinate reach any prescribed point at the end of the first passage.
It is therefore natural to try $N_{n}=2n+1$.
Writing $\phi_{g}(w)=n^{2}-n\sigma$, we would have
\[
  (n+1)^{2}-n\sigma=m^{2}-ms.
\]
For bounded phases, the real parts give $m\sim n$, while the imaginary parts give $\Ip s=(n/m)\Ip\sigma$.
Thus the two phases have asymptotically the same imaginary part.
Suppose now that $z_{*}$ is real.
Since $s$ stays in a fixed compact subset of $\mathcal{S}$, so does $\sigma$ for all large $n$.
Even if we impose this condition only on $\Gamma$, it holds throughout $V$ by the maximum principle,
since $\sigma$ depends holomorphically on $y$.
In particular, $|\Ip\sigma|<6/5$.
Since $\phi(z_{*})$ is real, Lemma~\ref{lem:heights} implies that $L_{\sigma}(z_{*})$
stays in a compact subset of $A_{\infty}$.
By Proposition~\ref{prop:transit}, every point $(z_{*},w)$ with $w\in\overline{\mathcal{T}_{n}(z_{*})}$
would therefore escape for all large $n$, leaving no point of $X$ inside the section.

If we wait $K_{n}$ steps between the two passages, then
\[
  (n+1)^{2}-n\sigma+K_{n}=m^{2}-ms.
\]
A wait of order $n^{2}$ allows us to change the ratio $n/m$ and hence the imaginary part of the second phase.
We shall arrange for the first coordinate to spend most of this time near the repelling fixed point $-1$.

\subsection{The two phases and the waiting time}\label{sec:two-phases}
By complex conjugation we may assume that $\Ip\phi(z_{*})\geqslant 0$.
As in Section~\ref{sec:passage-time} (see Figure~\ref{fig:exit-experiment}), we choose a phase
$\sigma_{*}$ such that
\[
  L_{\sigma_{*}}(z_{*})=-1.
\]
Putting $\tau_{n}(\sigma)=n^{2}-n\sigma$, we have by Proposition~\ref{prop:transit}
\[
  F_{\tau_{n}(\sigma_{*})}^{2n+1}(z_{*})\longrightarrow-1.
\]
We may moreover choose $\sigma_{*}$ so that $\Ip\sigma_{*}<-6/5$.
Indeed, since $-1\notin A_{\infty}$, all solutions of $\psi(Z)=-1$ lie outside
the strip $|\Ip Z|\leqslant 6/5$ by Lemma~\ref{lem:heights}.
By symmetry we may choose one in the lower half-plane.

\looseness=-1
Write $\theta=\phi(z_{*})+\sigma_{*}$ and $L=-\Ip\sigma_{*}>H/2$.
Then $\psi(\theta)=-1$.
Note that $\psi'(\theta)\ne0$, since both critical points of $f$ have their forward~orbits~in~$\Bf$.

To apply Proposition~\ref{prop:escape}, we want the second passage to start at $\beta_{m}(s)$
with $s$ close to the midline $\Ip s=-H/2$ of $\mathcal{S}$.
For $\sigma=\sigma_{*}$, the Fatou coordinates of $g$ at the end of the first passage
and at the start of the second are, respectively,
\[
  \begin{aligned}
    \tau_{n}(\sigma_{*})+2n+1 &=(n+1)^{2}-n\Rp\sigma_{*}+i\,nL,\\
    \beta_{m}(s) &=m^{2}-m\Rp s-i\,m\Ip s.
  \end{aligned}
\]
For each sufficiently large $n$, we first choose $m=m(n)$.
Since waiting leaves the imaginary part unchanged, we have $\Ip s=-nL/m$.
To bring $s$ close to the midline of $\mathcal{S}$, we take
\[
  m=\left\lfloor\frac{2Ln}{H}+\frac12\right\rfloor,
\]
so that $\Ip s\rightarrow-H/2$.

It remains to choose the waiting time.
Since \eqref{eq:phase-strip} leaves $\Rp s$ free, we may simply take $K_{n}=m^{2}-(n+1)^{2}$,
so that the square terms agree and $m\Rp s=n\Rp\sigma_{*}$.
We have $K_{n}\rightarrow\infty$ since $m/n\rightarrow 2L/H>1$.

\InsertFigure{dyn-clock}

Having chosen $m$ and $K_{n}$ for the phase $\sigma_{*}$, we now keep $n$, $m$ and $K_{n}$
fixed and let $\sigma$ vary near $\sigma_{*}$.
Putting $N_{n}=2n+1+K_{n}=m^{2}-n^{2}$, we obtain
\[
  \tau_{n}(\sigma)+N_{n}=\beta_{m}(s_{n}(\sigma)),\quad
  s_{n}(\sigma)=\frac{n}{m}\sigma.
\]
The maps $s_{n}$ converge locally uniformly to multiplication by $H/(2L)$,
which sends $\sigma_{*}$ to the midline of $\mathcal{S}$.
We may therefore choose $0<\delta<1/4$ so that, for all large $n$,
$s_{n}(\overline{\D(\sigma_{*},\delta)})$ lies in a fixed compact subset of $\mathcal{S}$.

In the Fatou coordinate of $g$, the initial disk $E_{n}=\D(n^{2}-n\sigma_{*},n\delta)$
is translated by $N_{n}$.
In the phase coordinate of the second passage, the translated disk has center $s_{n}(\sigma_{*})$
and radius $n\delta/m$ (Figure~\ref{fig:dyn-clock}).

\subsection{Two inverse branches}
Since $-1$ is repelling, the convergence of the first coordinate to $-1$ at the end of the first
passage alone does not ensure that the orbit stays near $-1$ for $K_{n}$ iterates.
To arrange the wait and reach a prescribed point $y\in\overline{V}$, we work backwards from $y$.

The arc $\eta$ defined in \eqref{eq:ray} gives a natural choice of cuts for the inverse of $f$.
Write $\bar{\eta}(t)=\overline{\eta(t)}$ and put
\[
  E=[0,+\infty)\cup\eta([0,+\infty))\cup\bar{\eta}([0,+\infty)),
    \quad D=\C\setminus E.
\]
Since $f(\eta(t))=\eta(t+1)$ and $f$ commutes with complex conjugation, we have $f(E)\subset E$.
Both critical values are endpoints of the cuts, and $-1\in D$.

\Needspace{6\baselineskip}
\begin{lemma}\label{lem:fixed-inverse}
There is an inverse branch $p:D\rightarrow D$ of $f$ fixing $-1$,
with $p^{j}\rightarrow-1$ locally uniformly on $D$.
There are a bounded domain $U_{0}$ containing $\overline{V}$ and an inverse branch
$l$ of $f$ defined near $\overline{U_{0}}$ such that $l(\overline{U_{0}})\subset D$.
\end{lemma}

\begin{proof}
Clearly, both $D$ and its complement in the sphere are connected, so $D$ is simply connected.
By monodromy, the local inverse of $f$ fixing $-1$ extends to a branch $p$ on $D$.
Since $f(E)\subset E$, we have $p(D)\subset D$.
As $p'(-1)=1/2$, Schwarz's lemma gives $p^{j}\to-1$ locally uniformly on $D$.

For $\Ip y>0$ the equation $f(z)=y$ has a unique root $l(y)$ in the lower half-plane.
Indeed, for $y$ just above zero this is the root near $\bar{e}$,
since $f^{-1}(0)=\{0,e,\bar{e}\}$ and $f'(0)=1$.
No root can cross the real axis as $y$ varies in the upper half-plane,
and the lower critical point has its critical value in the lower half-plane.
Thus $l$ is holomorphic.
For real $y$, strict monotonicity of $f$ on $\R$ gives exactly one real root.
The other two roots are nonreal and conjugate.
The lower root extends $l$ across $\R$.

For $\Ip y\geqslant 0$, the point $l(y)$ cannot lie on $\bar{\eta}$,
since $f$ takes this arc into the open lower half-plane.
Since $\overline{V}$ lies in the closed upper half-plane, $l(\overline{V})\subset D$.
We may now choose $U_{0}$ by compactness.
\end{proof}

Figure~\ref{fig:pull-regions} illustrates the two inverse branches.
For the unperturbed map $f$, the point $p^{K_{n}-1}(l(y))$ reaches $y$ after $K_{n}$ iterates.
The orbit stays near $-1$ except for a bounded number of final iterates, uniformly for $y\in\overline{V}$.

\InsertFigure{pull-regions}

\Needspace{6\baselineskip}
The corresponding inverse branches of $f_{w}$ are $l_{w}(y)=l(y-\pi^{2} w/4)$
and $p_{w}(y)=p(y-\pi^{2} w/4)$ whenever the right-hand sides are defined.
Since~$p'(-1)=1/2$, we can choose a disk $B=\D(-1,\epsilon)\Subset D$
and a constant $\kappa<1$ such that for all sufficiently small $w$,
\begin{equation}\label{eq:rep-inverse}
  p_{w}(\overline{B})\subset B,\quad
  |p_{w}'|\leqslant\kappa\quad\text{on }\overline{B}.
\end{equation}

The map from the fiber over $w_{k-1}$ to the fiber over $w_{k}=g(w_{k-1})$ is $f_{w_{k-1}}$.
We will therefore use $l_{w_{k-1}}$ or $p_{w_{k-1}}$ to pull a point in the latter fiber back one step.

\Needspace{9\baselineskip}
\subsection{Construction of the tubes}
We now carry out the same pullback for the successive fiber maps of $P$.
Write $\tau=\tau_{n}(\sigma)$, $s=s_{n}(\sigma)$ and $t=\tau+N_{n}=\beta_{m}(s)$.
For $y\in\overline{U_{0}}$, set
\[
  R_{n}(y,\sigma)=p_{w(t-K_{n})}\circ\cdots\circ p_{w(t-2)}
  \circ l_{w(t-1)}(y).
\]
The values $w(t-j)$, $1\leqslant j\leqslant K_{n}$, tend to zero uniformly
for $\sigma\in\overline{\D(\sigma_{*},\delta)}$, since $\Rp(t-j)\geqslant\Rp\tau+2n+1$.
By Lemma~\ref{lem:fixed-inverse}, $p^{k}\circ l$ maps $\overline{U_{0}}$ into $B$ for some fixed $k$.
By continuity, the composition of the $k+1$ rightmost inverse branches in the
definition of $R_{n}$ also maps $\overline{U_{0}}$ into $B$ for all sufficiently large $n$.
The remaining branches map $\overline{B}$ into $B$ by \eqref{eq:rep-inverse}.
Thus $R_{n}$ is holomorphic near $\overline{U_{0}}\times\overline{\D(\sigma_{*},\delta)}$ and
\[
  R_{n}(y,\sigma)\longrightarrow-1\quad\text{uniformly on this product.}
\]
Indeed, given an open neighborhood of $-1$, choose $j$ so that it contains $p^{j}(\overline{B})$.
Since $K_{n}\rightarrow\infty$, for all large $n$ the composition of the $K_{n}-j$
rightmost branches in $R_{n}$ maps $\overline{U_{0}}$ into $B$.
The composition of the $j$ leftmost branches converges uniformly to $p^{j}$ on $\overline{B}$.
By construction, $F_{t-K_{n}}^{K_{n}}(R_{n}(y,\sigma))=y$.
In forward time, the first coordinate stays in $B$ throughout the wait
except possibly for the last $k+1$ steps.

\InsertFigure{waiting}

Since $t-K_{n}=\tau_{n}(\sigma)+2n+1$, it suffices to send $z$ to $R_{n}(y,\sigma)$
in the first $2n+1$ steps.
For $(z,y)$ near $\{z_{*}\}\times\overline{U_{0}}$, we therefore seek a phase $\sigma$ satisfying
\[
  G_{n}(z,y,\sigma):=F_{\tau_{n}(\sigma)}^{2n+1}(z)-R_{n}(y,\sigma)=0.
\]
By Proposition~\ref{prop:transit} and the uniform convergence $R_{n}\rightarrow-1$,
$G_{n}\rightarrow\psi(\phi(z)+\sigma)+1$ uniformly for $z$ near $z_{*}$,
$y\in\overline{U_{0}}$ and $\sigma\in\overline{\D(\sigma_{*},\delta)}$.
At $(z_{*},\sigma_{*})$ the limit vanishes and its derivative with respect to $\sigma$ is $\psi'(\theta)\ne0$.
Taking $\delta$ smaller if necessary, choose a disk $Q=\D(z_{*},\rho)\Subset\Bf$
such that $\psi$ is univalent on a neighborhood of
$\phi(\overline{Q})+\overline{\D(\sigma_{*},\delta)}$
and $\theta-\phi(z)\in\D(\sigma_{*},\delta)$ for all $z\in\overline{Q}$.
This is the unique zero of the limit in the closed phase disk.

The fixed target $-1$ in Figure~\ref{fig:exit-experiment} is now replaced by $R_{n}(y,\sigma)$,
which depends on $\sigma$.
By Rouch\'e's theorem, for all sufficiently large $n$
and each $(z,y)\in\overline{Q}\times\overline{U_{0}}$, the equation $G_{n}(z,y,\sigma)=0$
has a unique simple root $\sigma_{n}(z,y)$ in this disk.
By the implicit function theorem and uniqueness, $\sigma_{n}$ is holomorphic in a
neighborhood of $\overline{Q}\times\overline{U_{0}}$.

Let $\sigma=\sigma_{n}(z,y)$ and $s=s_{n}(\sigma)$, and set
$\iota_{n}(z,y)=(z,w(\tau_{n}(\sigma)))$.
By construction (Figure~\ref{fig:waiting}),
\begin{equation}\label{eq:end-wait}
  P^{N_{n}}\iota_{n}(z,y)=(y,w(\beta_{m}(s))).
\end{equation}
Thus $(z,w)\mapsto(z,Q_{w,N_{n}}(z))$ is a holomorphic left inverse of $\iota_{n}$.
In particular, $\iota_{n}$ maps $Q\times U_{0}$ biholomorphically onto an open set.

Define $\mathcal{T}_{n}=\iota_{n}(Q\times V)$ (Figure~\ref{fig:tubes}).
Since $\overline{V}$ is a compact subset of $U_{0}$ and $\iota_{n}$ preserves the first coordinate,
the closure of $\mathcal{T}_{n}$ in $Q\times\C$ is $\iota_{n}(Q\times\overline{V})$.
Hence
\[
  \partial_{Q\times\C}\mathcal{T}_{n}=\iota_{n}(Q\times\Gamma).
\]
As $(z,y)$ ranges over $Q\times\Gamma$, the phases $s_{n}(\sigma_{n}(z,y))$ stay
in a fixed compact subset of $\mathcal{S}$.
By \eqref{eq:end-wait} and Proposition~\ref{prop:escape}, every point of the relative
boundary escapes under $P$.
Hence this boundary is disjoint from $X$.

\Needspace{9\baselineskip}
\subsection{A holomorphic graph in the common boundary}
It remains to find a holomorphic map $\gamma_{n}:Q\rightarrow\Bg$ such that
$(z,\gamma_{n}(z))\in X\cap\mathcal{T}_{n}$ for every $z\in Q$.
Recall that $f(i)=-1$, whereas $f_{u}(i)=-1+\pi^{2}u/4$.

For large $R$, let $P_{R}=\D(1/(2R),1/(2R))\subset\Bg$.
We first continue the repelling fixed point $-1$ of $f$ to an invariant graph
$\{(r(u),u):u\in P_{R}\}$, with $r(u)\rightarrow-1$ as $u\rightarrow 0$.
Since $P_{R}=\{u:\Rp(1/u)>R\}$ and $1/g(u)=1/u+1+O(u^{2})$, we have $g(P_{R})\subset P_{R}$.
For $u\in P_{R}$, pull $\overline{B}$ back from the fiber over $g^{j}(u)$ to the fiber over $u$,
using the branch near $-1$ at every step.
The resulting sets
\[
  B_{j}(u)=p_{u}\circ p_{g(u)}\circ\cdots\circ
  p_{g^{j-1}(u)}(\overline{B})
\]
are nested and have diameters at most $\kappa^{j}\operatorname{diam} B$ by \eqref{eq:rep-inverse}.
Their intersection is a single point $r(u)$ (Figure~\ref{fig:dyn-graph}).
Applying the same inverse branches to $-1$ gives holomorphic functions of $u$ converging uniformly to $r$.
By construction,
\[
  f_{u}(r(u))=r(g(u)).
\]
Given an open neighborhood of $-1$, choose $j$ so large that it contains $p^{j}(\overline{B})$.
For this fixed $j$, the sets $B_{j}(u)$ converge to $p^{j}(\overline{B})$ as $u\rightarrow 0$ in $P_{R}$.
Thus the neighborhood contains $B_{j}(u)$ and hence $r(u)$ for all sufficiently small $u\in P_{R}$.
This proves that $r(u)\rightarrow-1$.

The disk $\overline{B}$ is the image of $B_{j}(u)$ under $Q_{u,j}$ for every $j$.
Since $B_{j}(u)$ shrinks to $r(u)$ while its image has fixed positive spherical diameter,
the family $(Q_{u,j})_{j}$ cannot be equicontinuous at $r(u)$.
Hence $r(u)\in J_{u}$.

\InsertFigure{dyn-graph}

We now choose $y$ near $i$ so that $P(y,w(t))$ belongs to this graph.
Writing $t=\tau_{n}(\sigma_{n}(z,y))+N_{n}$, we need to solve
\[
  f(y)+\frac{\pi^{2}}{4}w(t)=r(w(t+1)).
\]
\Needspace{6\baselineskip}
\noindent As $n\rightarrow\infty$, the two sides converge to $f(y)$ and $-1$, respectively,
uniformly for $z\in Q$ and $y$ near $i$.
The point $i$ is a simple root of $f(y)=-1$.
Applying Rouch\'e's theorem on a sufficiently small circle about $i$ in $V$,
we obtain a unique simple root $y_{n}(z)$ inside the circle for all large $n$.
As before, $y_{n}$ is holomorphic on $Q$.

Set $\gamma_{n}(z)=\prw\iota_{n}(z,y_{n}(z))$.
By \eqref{eq:end-wait} and the choice of $y_{n}(z)$, the orbit of $(z,\gamma_{n}(z))$
meets the invariant graph after $N_{n}+1$ iterates.
Since $r(u)\in J_{u}$ for all $u\in P_{R}$, it follows from \eqref{eq:pull-julia}
that $z\in J_{\gamma_{n}(z)}$.
By Proposition~\ref{prop:components}, $(z,\gamma_{n}(z))\in X$.
Since $y_{n}(z)\in V$, we also have $(z,\gamma_{n}(z))=\iota_{n}(z,y_{n}(z))\in\mathcal{T}_{n}$.

\begin{proof}[Proof of Proposition~\ref{prop:separation}]
We have proved \eqref{eq:wall}.
By construction, $\mathcal{T}_{n}\subset Q\times w(E_{n})$,
where $E_{n}=\D(n^{2}-n\sigma_{*},n\delta)$.
Since $\delta<1/4$, these disks are pairwise disjoint for all sufficiently large $n$.
Indeed, for distinct large integers $n$ and $j$, the distance between their centers is
\[
  |n-j|\,|n+j-\sigma_{*}|\geqslant n+j-|\sigma_{*}|>\delta(n+j).
\]
The univalence of $w$ on a right half-plane gives the same conclusion for the tubes.
By \eqref{eq:inverse-base}, $\sup_{\tau\in E_{n}}|w(\tau)|\rightarrow 0$,
so $\gamma_{n}\rightarrow 0$ uniformly on $Q$.
The case $\Ip\phi(z_{*})<0$ follows by complex conjugation.
\end{proof}

\clearpage
\noindent\textbf{Declaration of AI use.}
The author developed the proofs in part through discussions with
OpenAI's ChatGPT, which also proposed some of the key mathematical
ideas in this paper.
ChatGPT further assisted with literature searches, numerical
experiments, drafting and revising the manuscript, preparing figures,
checking notation, and \LaTeX{} typesetting.
The author has personally worked through all the proofs and takes
full responsibility for the mathematical content, the final text,
and the accuracy of the references.

\end{document}